\documentclass[onecolumn]{IEEEtran}
\usepackage{cite}
\usepackage{amsmath,amssymb,amsfonts}
\usepackage{algorithmic}
\usepackage{graphicx}
\usepackage{textcomp}
\usepackage{mathrsfs}

\usepackage{stmaryrd}
\usepackage{epsfig} 
\usepackage{comment}
\usepackage{bm}
\usepackage{color}
\usepackage{algorithm}
\newtheorem{problem}{Problem}
\newtheorem{proposition}{Proposition}

\newtheorem{lemma}{Lemma}
\newtheorem{theorem}{Theorem}
\newtheorem{corollary}{Corollary}
\newtheorem{assumption}{Assumption}
\newtheorem{rmk}{Remark}
\newcommand{\argmax}{\mathop{\rm arg~max~}\limits}

\usepackage{bbm}

\def\BibTeX{{\rm B\kern-.05em{\sc i\kern-.025em b}\kern-.08em
    T\kern-.1667em\lower.7ex\hbox{E}\kern-.125emX}}
\begin{document}
\title{Sparse Actuator Placement for Infinite-Dimensional Networked Systems: Application to Graphon-Based Control}
\author{Takuya Ikeda and Kenji Kashima
\thanks{This work was supported in part by the Japan Society for the Promotion of Science (JSPS) KAKENHI under Grant JP24K17300.}
\thanks{T. Ikeda is with the Faculty of Environmental Engineering, 
University of Kitakyushu, Fukuoka, 808-0135, Japan
(e-mail: t-ikeda@kitakyu-u.ac.jp). }
\thanks{K. Kashima is with
Graduate School of Informatics, Kyoto University, Kyoto, 606-8501, Japan
(e-mail: kk@i.kyoto-u.ac.jp).}
}

\maketitle

\begin{abstract}
This study considers two sparsity-constrained actuator placement problems for infinite-dimensional linear systems based on the linear quadratic (LQ) cost.
To enlarge the set of initial states for which the LQ cost is at most one, the first problem maximizes a weighted sum of the sizes of the set along the eigenvectors of the state operator describing the network topology between nodes, under the assumption that the state operator is diagonalizable.
The problem is computationally challenging, since it involves infinitely many directional terms and combinatorial sparsity constraints on the fraction of control nodes.
We derive sufficient conditions under which an approximate solution can be obtained by solving a relaxed problem with finitely many directional terms and convexified constraints. 
The second problem maximizes the trace of a weighted inverse of the solution to the corresponding Riccati equation, which serves as a measure of the average control performance.
We show the existence and the structure of optimal solutions via a greedy thresholding rule. 
Unlike the first formulation, the second one can be made independent of the choice of eigenvectors of the state operator, which enables us to discuss the controllability performance based on the underlying network topology.
Based on this property, we further analyze a reformulated optimization problem on the graphon space equipped with the cut distance. 
We show that the resulting value function is H\"{o}lder continuous on the space. 
The proposed method is illustrated through numerical examples. 
\end{abstract}

\begin{IEEEkeywords}
optimal control, 
sparse control, 
resource-aware control, 
large-scale networked systems,
graphon,
cut distance.
\end{IEEEkeywords}

\section{Introduction}\label{sec:introduction}

The control of large-scale networked systems is typically subject to economic constraints, physical limitations, and scalability challenges. 
This naturally calls for methods that efficiently select a subset of nodes to which limited control resources should be allocated.
The selected nodes are called {\em control nodes}, 
and the task of identifying them is referred to as the {\em actuator placement problem}.
This problem plays a fundamental role in achieving desirable control performance in complex networked systems
and has a wide range of applications, including 
power systems~\cite{LiuClaLee16},
vibration engineering~\cite{BraCol21},
neuroscience~\cite{ManBarBen24},
and social networks~\cite{CheYon21}.

In the literature, actuator placement methods have been extensively investigated for finite-dimensional linear systems consisting of a finite number of nodes, with the aim of reducing the required input energy~\cite{SumCorLyg16,SumKam19,BalJosThe24,SumSha16, DinWenLi19,IkeOhtKas24,SumLyg14,ManKutBru22,CaoLiZouHu24,TahSha26}. 
Standard metrics to quantify the input energy include the log-determinant, the maximum eigenvalue, and the trace of the inverse of the controllability Gramian.
For example, the trace metric is related to the average energy required to move the system around on the state space.
Due to the large-scale nature of the systems and the combinatorial structure arising from the sparsity constraints on the number of control nodes, 
it is challenging to find the optimal set of control nodes.
To address this issue, the study~\cite{SumCorLyg16} showed that the log-determinant metric is a submodular set function and proposed a greedy algorithm with performance guarantees. 
Furthermore, the study~\cite{SumKam19} extended this analysis to non-submodular metrics, such as the maximum eigenvalue and the trace of the inverse of the Gramian, by deriving bounds on the submodularity ratio and curvature. 
Greedy-based methods have also been applied to time-varying actuator placement problems~\cite{BalJosThe24}.
As an alternative approach, convex relaxation-based methods have been proposed~\cite{SumSha16, DinWenLi19, IkeOhtKas24}.

On the other hand, the control of extremely large-scale networks naturally motivates the use of infinite-dimensional representations where the number of nodes is infinite.
Their key advantages include the ability to derive scalable solutions that do not explicitly depend on the exact number of nodes and the ability to describe the system using only the essential connectivity pattern rather than detailed individual interactions.
In this context, recent studies~\cite{GaoCai20,IkeNag26} investigated optimal control problems for infinite-dimensional systems where the network topology is defined by a function called a graphon, which represents edge weights between nodes and can be viewed as the limit of a graph sequence as the number of nodes tends to infinity. 
Based on the graph limit theory, they showed that approximate solutions for finite-dimensional systems can be derived from the optimal solutions for the corresponding limiting graphon systems.
The infinite-dimensional representations are also used in mean field games~\cite{CarDel13}, where the interactions of a large population of agents are captured through a mean field, and the solution to the limiting game with an infinite population provides an approximate Nash equilibrium for games with a finite population.

This paper considers actuator placement problems for infinite-dimensional networked systems.
For infinite-dimensional systems, the property that the state can be steered to any point in the state space is referred to as the exact controllability, and it is known that this condition is generally difficult to satisfy~\cite{CurZwa20}.
For example, 
when the input space is finite-dimensional, 
or when the state operator and the input operator are integral operators defined by graphons,
the controllability Gramian becomes compact, and hence the exact controllability does not hold~\cite{CurZwa20,GaoCai20}.
In such cases, the Gramian does not admit a bounded inverse, and hence the quantitative metrics involving the inverse of the Gramian may be difficult to apply.
Moreover, in large-scale systems, model uncertainties and external disturbances are typically inevitable.
Hence, the control design based on terminal costs would be more practical than those imposing strict terminal constraints.
For these reasons, this paper employs the LQ cost as the quantitative measure of controllability, which consists of the input energy and the terminal state cost.

This paper considers two optimization problems based on the LQ cost.
In the first formulation, 
we note that the difficulty of control in networked systems depends on the network topology, 
and the required LQ cost varies according to the direction of the initial state.
To make efficient use of limited control resources, 
it would be reasonable to prioritize the directions of initial states according to their importance,
while taking into account 
the control objectives (e.g., reducing the costs for initial states that are difficult to control)
and any available information (e.g., prior knowledge about the tendency of initial states).
Motivated by these considerations, we formulate an actuator placement problem that enlarges the set of initial states for which the LQ cost is at most one, while incorporating relative priorities for each direction.
More precisely, the problem maximizes the weighted sum of the sizes of the set of initial states along the eigenvectors of the state operator describing the network topology, under the assumption that the state operator is diagonalizable.
The resulting problem is computationally challenging, 
since the cost function contains infinitely many directional terms and the sparsity constraints on the fraction of control nodes are combinatorial.
To address these issues, we derive sufficient conditions under which an approximate solution can be obtained by solving a relaxed problem that maximizes the sum of finitely many directional terms under convex constraints.

In the second formulation, we consider a controllability measure based on the average control performance.
More precisely, we formulate an optimization problem that maximizes the trace of a weighted inverse of the solution to the corresponding Riccati equation.
We show the existence and the structure of optimal solutions via a greedy thresholding rule.
Unlike the first formulation, the second one can be made independent of the choice of eigenvectors of the state operator.
This property enables us to discuss the controllability performance based on the underlying network topology. 
We then study how the controllability performance is affected by perturbations of the network topology itself.
Since nodes are assigned arbitrary labels in the state-space representation, an appropriate distance that is invariant under node relabeling and determined by structural characteristics is needed to quantify perturbations of the network topology.
To this end, we represent the network topology by a graphon and reformulate the optimization problem on the space of graphons equipped with the cut distance. 
The cut distance identifies graphons up to measure preserving transformations, 
and it is used in graph limit theory to capture structural discrepancies between graphons independently of particular node labelings~\cite{lov12}.
Under a mild assumption, we show that the resulting value function is H\"{o}lder continuous on the graphon space.

Design methodologies based on the LQ cost for infinite-dimensional systems have been studied~\cite{Mor11,MorYan15,WuJacElb16}. 
However, in most existing studies, the locations of a finite number of actuators are optimized over a compact set.
In contrast, our problem optimizes a binary-valued function under a combinatorial sparsity constraint on the fraction of control nodes.
In more recent studies, the locations of actuators are also optimized in a function space~\cite{KalKunStu18,VesMor23}.
These studies, however, aim to mitigate the worst-case LQ cost over a set of possible initial conditions.
In contrast, this paper considers the controllability across the entire state space while assigning priority to different directions. 
Furthermore, existing studies on graphon control~\cite{GaoCai20,IkeNag26} use the cut norm to measure differences between underlying graphons, whereas our approach employs the cut distance to better capture structural differences. 
For example, the H\"{o}lder continuity of the value function with respect to the cut distance guarantees identical optimal values for systems that differ only in node labeling, whereas this invariance does not follow from the H\"{o}lder continuity with respect to the cut norm.

The remainder of this paper is organized as follows.  
Section~\ref{sec:formulation} formulates our actuator placement problems. 
Section~\ref{sec:analysis_comp} presents the approximation result for the relaxed optimization problem in the first formulation 
and the existence and the structure of optimal solutions for the second formulation.
Section~\ref{sec:graphon} reformulates the second problem on the graphon space and shows the H\"{o}lder continuity of the resulting value function.
Section~\ref{sec:example} illustrates the proposed method through numerical examples. 
Finally, Section~\ref{sec:conclusion} concludes the paper.

\subsection*{Notation}\label{sec:math}
The sets of all positive integers, real numbers, and non-negative real numbers 
are denoted by $\mathbb{N}$, $\mathbb{R}$, and $\mathbb{R}_{\geq0}$, respectively.
For any $n\in\mathbb{N}$, we denote the set $\{1, 2, \dots, n\}$ by $\left\llbracket n \right\rrbracket$.
For any $n\in\mathbb{N}$ and $E\subset\mathbb{R}$,
$a=\left[a_1, a_2, \dots, a_n\right]^{\top}\in E^{n}$ signifies that $a_i\in E$ for all $i \in \left\llbracket n \right\rrbracket$.
The Lebesgue measure on ${\mathbb{R}}$ is denoted by $\mu$. 
For a measurable function $S: [0,1] \to \mathbb{R}$, its $L^0$ norm is defined by
$\left\| S \right\|_{0} = \mu\left(\left\{\alpha \in [0, 1]: S(\alpha) \neq 0 \right\}\right)$,
and its $L^p$ norm is denoted by $\| S \|_p$ for $p \in (0, \infty]$.
The set of all functions that have a finite $L^p$ norm on the interval $[0,1] \subset \mathbb{R}$ is denoted by $L^p_{[0,1]}$.
The indicator function of a set $\Omega \subset \mathbb{R}$ is denoted by $\mathbbm{1}_{\Omega}$.
A property is said to hold almost everywhere (a.e.) if it holds everywhere except on some null set.
For any $q: \mathbb{N} \to \mathbb{R}$, we define $\| q \|_{\ell^2} = \left( \sum_{i=1}^{\infty} q_i^2 \right)^{1/2}$, and let $\ell^2$ denote the set of all $q$ such that $\| q \|_{\ell^2} < \infty$.
A map $\psi: [0, 1] \to [0,1]$ is said to be measure preserving, if $\psi^{-1}(\Omega)$ is measurable for any measurable set $\Omega \subset [0,1]$, and $\mu(\psi^{-1}(\Omega)) = \mu(\Omega)$.
A measure preserving map $\psi$ is said to be invertible, if it is bijective and $\psi^{-1}$ is also measure preserving.
Let $X$, $X_1$, and $X_2$ be Banach spaces.
The identity operator on $X$ is denoted by $I_X$ or simply $I$.
The dual space of $X$ is denoted by $X^\ast$. 
For a bounded linear operator $A: X_1 \to X_2$, its operator norm is denoted by $\left\| A \right\|_{\mathrm{op}}$. 
The set of all bounded linear operators from $X_1$ to $X_2$ is denoted by $\mathcal{L}(X_1, X_2)$.
For $X_1 = X_2$, $\mathcal{L}(X_1, X_2)$ is simply denoted by $\mathcal{L}(X_1)$.
Let $\mathcal{H}$, $\mathcal{H}_1$, and $\mathcal{H}_2$ be Hilbert spaces.
An inner product on $\mathcal{H}$ is denoted by $(\cdot, \cdot)_{H}$ or simply $(\cdot, \cdot)$.
The adjoint operator of $A \in \mathcal{L}(\mathcal{H}_1, \mathcal{H}_2)$ is denoted by $A' $. 
An operator $A \in \mathcal{L}(\mathcal{H})$ is said to be self-adjoint if $A = A'$.
A self-adjoint operator $A \in \mathcal{L}(\mathcal{H})$ is said to be non-negative if $(Ax, x) \geq 0$ for all $x \in \mathcal{H}$;
$A$ is said to be positive if $(Ax, x) > 0$ for all nonzero $x \in \mathcal{H}$;
and $A$ is said to be coercive if there exists $\kappa>0$ such that $(Ax, x) \geq \kappa (x, x)$ for all $x \in \mathcal{H}$.
The set of all coercive operators in $\mathcal{L}(\mathcal{H})$ is denoted by $\mathcal{L}_{\mathrm{c}}(\mathcal{H})$.
An operator $A \in \mathcal{L}(L^2_{[0,1]})$ is said to be diagonalizable, if there exists an orthonormal basis of $L^2_{[0,1]}$ consisting of eigenvectors of $A$.
For any compact operator $A \in \mathcal{L}(L^2_{[0,1]})$, 
let $\| A \|_1=\sum_{i=1}^{\infty} s_i(A)$ denote the trace norm of $A$, 
and let $\mathcal{L}^1(L^2_{[0,1]})=\{A: \| A \|_1<\infty\}$ denote the trace class,
where $s_i(A)$ is the $i$th singular value of $A$.
Let $\mathcal{L}_{\geq 0}^1(L^2_{[0,1]})$ denote the set of all non-negative operators in $\mathcal{L}^1(L^2_{[0,1]})$.
For any $A \in \mathcal{L}^1(L^2_{[0,1]})$, let $\mathrm{tr}[A]=\sum_{i=1}^{\infty} (A \phi_i, \phi_i)$ denote the trace of $A$, where $\{\phi_i\}$ is an arbitrary orthonormal basis of $L^2_{[0,1]}$.
\section{Problem Formulation}\label{sec:formulation}

Let us consider an infinite-dimensional networked system described by 
\begin{align}\label{eq:system}
	\dot{x}(t) = Ax(t) + B_S u(t), \quad 0 \leq t \leq t_f,
\end{align}
where 
$x(t) \in L^2_{[0,1]}$ is the state at time $t$, with initial state $x_0$; 
$u(t) \in L^2_{[0,1]}$ is the control input at time $t$;
$A \in \mathcal{L}(L^2_{[0,1]})$ is the state operator describing the network topology;
$B_S \in \mathcal{L}(L^2_{[0,1]})$ is a multiplication operator defined by $(B_S u) (\alpha) = S(\alpha) u(\alpha)$ for $u \in L^2_{[0,1]}$ and $\alpha \in [0,1]$;
$S(\cdot) \in [0, 1]$ represents the spatial location of control inputs, where $S(\alpha)$ indicates the degree to which the node $\alpha$ is affected by the input;
and $t_f>0$ is the final time of control. 

This paper considers actuator placement problems based on the LQ cost, which is quantified by
\begin{equation*}
	\int_{0}^{t_f} \left\|u(t)\right\|_{2}^2 dt+ \left(P_0 x(t_f), x(t_f) \right).
\end{equation*}
The first term penalizes the control input over the time interval $[0,t_f]$, and the second term penalizes the deviation of the terminal state from the origin. 
The operator $P_0$ represents the trade-off between the control effort and the terminal state cost.
Throughout the paper, we assume that $P_0$ is coercive, i.e., $P_0 \in \mathcal{L}_{\mathrm{c}}(L^2_{[0,1]})$.
In this setting, $P_0$ has a bounded inverse~\cite[Lemma A.3.83]{CurZwa20}.
The inverse is denoted by $Q_0$, i.e., $Q_0 = {P_0}^{-1} \in \mathcal{L}(L^2_{[0,1]})$.
It is known that the optimal value of the LQ optimal control problem is given by $(x_0, P(t_f)x_0)$, 
where $P$ is the mild solution of the Riccati equation~\cite{BenDaDelMit07}:
\[
	\dot{P}(t) = A'P(t) + P(t)A - P(t) B_S B_S' P(t),\quad P(0) = P_0.
\]


\subsection{Directional controllability}\label{subsec:geometric}

To identify an effective set of control nodes, the first formulation aims to enlarge the set of initial states for which the optimal LQ cost is at most a prescribed bound.
Specifically, we aim to enlarge the following set $\mathcal{R}_1$, where the upper bound on the LQ cost is normalized to one:
\[
	\mathcal{R}_1 = \left\{ x_0 \in L^{2}_{[0, 1]}: (x_0, P(t_f) x_0) \leq 1 \right\}.
\]
To formulate the problem, we note that the difficulty of control in networked systems depends on the network topology $A$.
For example, if the initial state has a large component along an eigenvector corresponding to a large positive eigenvalue of $A$, a large amount of control effort is required to steer the state toward the origin.  
Hence, when initial states are expected to have large components in such directions, it would be reasonable to enlarge the set $\mathcal{R}_1$ along those directions.
For this reason, we optimize the control nodes by assigning priorities to the eigenvector directions of $A$. 
In this formulation, we put the following assumption on $A$.
Under this assumption, let $\{ \lambda_i \} \subset \mathbb{R}$ denote the eigenvalues of $A$, 
and let $\{ \phi_i \} \subset L^2_{[0,1]}$ denote the corresponding eigenvectors that form an orthonormal basis of $L^2_{[0,1]}$.

\begin{assumption}\label{ass:A}
The operator $A$ in~\eqref{eq:system} is diagonalizable.
\end{assumption}

We first provide a geometric property of $\mathcal{R}_1$ using support hyperplanes.

\begin{proposition}\label{prop:geo}
Suppose Assumption~\ref{ass:A} holds and $P_0 \in \mathcal{L}_{\mathrm{c}}(L^2_{[0,1]})$.
Fix any $S\in L^{\infty}_{[0,1]}$, and let 
\[
	Q(t) = e^{-A t} Q_0 e^{-A' t} + \int_{0}^{t} e^{-A\tau} B_S B_S' e^{-A' \tau} d\tau
\]
for $t \in [0, t_f]$.
For $i \in \mathbb{N}$, define
\begin{equation}\label{eq:di}
	d_i = \sqrt{(\phi_i, Q(t_f) \phi_i)}
\end{equation}
and the hyperplanes $\mathcal{H}_{i}^{+}, \mathcal{H}_{i}^{-}\subset L^2_{[0,1]}$ by
\[
	\mathcal{H}_{i}^{+} = \left\{ x: (x, \phi_i) = d_i \right\}, \quad
	\mathcal{H}_{i}^{-} = \left\{ x: (x, \phi_i) = -d_i \right\}.
\]
Then, for each $i \in \mathbb{N}$, the hyperplanes $\mathcal{H}_{i}^{+}$ and $\mathcal{H}_{i}^{-}$ are the unique supporting hyperplanes to the set $\mathcal{R}_1$ at the boundary points $\frac{1}{d_i} Q(t_f) \phi_i$ and $-\frac{1}{d_i} Q(t_f) \phi_i$, respectively.
\end{proposition}

\begin{IEEEproof}
See Appendix~\ref{app:geo}.
\end{IEEEproof}

Proposition~\ref{prop:geo} states that each quantity $d_i$ represents the maximum absolute value of the coordinate in the direction $\phi_i$ within $\mathcal{R}_1$, i.e.,
$\max_{x \in \mathcal{R}_1} |(x, \phi_i)| = d_i$.
Based on this property, we consider the maximization problem of a weighted sum of $\{d_i\}$, where the weights represent the priorities assigned to the respective eigenvector directions.
Considering the limited control resources, we introduce a sparsity constraint 
which bounds the fraction of control nodes by $p \in (0,1)$.
This constraint is represented by $S \in \mathcal{S}_0$, where
\[
	\mathcal{S}_0 = 
	\left\{ S \in L^{\infty}_{[0, 1]} : 
		S(\alpha) \in \{0,1\} \text{ for a.e.~} \alpha, 
		~ \|S\|_{0} \leq p \right\}.
\]
Then, for any $S \in \mathcal{S}_0$ we have
\begin{align*}
	d_i
	= \sqrt{e^{-2\lambda_i t_f} (\phi_i, Q_0 \phi_i) + \int_{0}^{1} a_i \phi_i(\alpha)^2 S(\alpha) d\alpha},
\end{align*}
where $a_i = \int_{0}^{t_f} e^{-2\lambda_i \tau} d\tau > 0$, 
and the equality follows from~\eqref{eq:intro_cost} in Appendix~\ref{app:geo}, $B_S' = B_S$, and $S(\alpha)\in\{0, 1\}$ for almost all $\alpha$.
Thus, given a weight sequence $\{\theta_i\} \subset \mathbb{R}_{\geq 0}$ that represents the priorities assigned to the directions $\phi_i$,
the cost function $J: L^{\infty}_{[0,1]} \to \mathbb{R}$ is defined by
\begin{align*}
	J(S) = \sum_{i=1}^{\infty} \theta_i \sqrt{r_i + f_i(S)}, \quad
	r_i = e^{-2\lambda_i t_f} (\phi_i, Q_0 \phi_i), 
	\quad f_i(S) = \int_{0}^{1} a_i \phi_i(\alpha)^2 S(\alpha) d\alpha.
\end{align*}
The sequence $\{\theta_i\} \subset \mathbb{R}_{\geq 0}$ is normalized so that $\sum_{i=1}^{\infty} \theta_i = 1$,
which ensures that the cost function is finite for every $S\in L^\infty_{[0,1]}$.
We denote the set of all such sequences by $\Theta$.

Accordingly, under Assumption~\ref{ass:A}, the first optimization problem is formulated as follows.

\begin{problem}\label{prob:main_limit}
For $A\in\mathcal{L}(L^2_{[0,1]})$, $P_0 \in \mathcal{L}_{\mathrm{c}}(L^2_{[0,1]})$, $t_f>0$, $p \in (0,1)$, and $\{\theta_i\} \in \Theta$,
find a function $S\in\mathcal{S}_0$ that maximizes $J(S)$.
\end{problem}

Problem~\ref{prob:main_limit} poses computational challenges due to two factors:  
(i) the function $J$ involves infinitely many terms, and  
(ii) the set $\mathcal{S}_0$ has a combinatorial structure.  
To address these challenges, we introduce three relaxed formulations, given as Problems~\ref{prob:main_finite},~\ref{prob:convex_limit}, and~\ref{prob:convex_finite}.  
For this purpose, we define the relaxed cost function $J_n$ and the convexified constraint set $\mathcal{S}_1$ by
\begin{align*}
	J_n(S) = \sum_{i=1}^{n} \theta_i \sqrt{r_i + f_i(S)}, \quad
	\mathcal{S}_1 = \left\{ S \in L^{\infty}_{[0, 1]}: S(\alpha) \in [0, 1] \mbox{~for~a.e.~} \alpha, \|S\|_{1} \leq p \right\}.
\end{align*}
Problem~\ref{prob:main_finite} replaces the cost function $J$ with its finite-term approximation $J_n$, whereas Problem~\ref{prob:convex_limit} replaces the constraint set $\mathcal{S}_0$ with its convex relaxation $\mathcal{S}_1$.
Problem~\ref{prob:convex_finite} incorporates both relaxations.
The problems are formulated as follows.

\begin{problem}\label{prob:main_finite}
For $A\in\mathcal{L}(L^2_{[0,1]})$, $P_0 \in \mathcal{L}_{\mathrm{c}}(L^2_{[0,1]})$, $t_f>0$, $p \in (0,1)$, $\{\theta_i\} \in \Theta$, and $n\in\mathbb{N}$,
find a function $S\in\mathcal{S}_0$ that maximizes $J_n(S)$.
\end{problem}

\begin{problem}\label{prob:convex_limit}
For $A\in\mathcal{L}(L^2_{[0,1]})$, $P_0 \in \mathcal{L}_{\mathrm{c}}(L^2_{[0,1]})$, $t_f>0$, $p \in (0,1)$, and $\{\theta_i\} \in \Theta$,
find a function $S\in\mathcal{S}_1$ that maximizes $J(S)$.
\end{problem}

\begin{problem}\label{prob:convex_finite}
For $A\in\mathcal{L}(L^2_{[0,1]})$, $P_0 \in \mathcal{L}_{\mathrm{c}}(L^2_{[0,1]})$, $t_f>0$, $p \in (0,1)$, $\{\theta_i\} \in \Theta$, and $n\in\mathbb{N}$,
find a function $S\in\mathcal{S}_1$ that maximizes $J_n(S)$.
\end{problem}

As the main result for this formulation, we provide sufficient conditions under which approximate solutions to Problem~\ref{prob:main_limit} can be obtained by solving Problem~\ref{prob:convex_finite} for sufficiently large $n$; 
see Theorem~\ref{thm:convergence} in Section~\ref{subsec:priority}.
We use the following notations regarding the optimal values of these problems:
\begin{align*}
	&V^{(k)} = \sup_{S \in \mathcal{S}_k} J(S), \quad V_n^{(k)} = \sup_{S \in \mathcal{S}_k} J_n(S), \quad k \in \{0, 1\}.
\end{align*}

\subsection{Average controllability}\label{subsec:trace}

In the second formulation, we consider the average controllability performance.
For the cost function, the trace metric is widely employed, e.g.,~\cite{SumLyg14,SumCorLyg16,SumKam19,ManKutBru22}.
For finite-dimensional systems, one can employ the trace of the inverse of the solution to the corresponding Riccati equation, where the inverse corresponds to $Q(t_f)$ in this paper. 
This quantity is inversely related to the average of the optimal LQ costs to steer the state toward the origin from initial states on the unit sphere in the state space.
In our infinite-dimensional setting, however, the operator $Q(t_f)$ has the bounded inverse $P(t_f)$, and hence $Q(t_f)$ does not belong to the trace class $\mathcal{L}^1(L^2_{[0,1]})$.
Moreover, as mentioned above, it would be reasonable to incorporate priorities assigned to the directions of $\mathcal{R}_1$ to be enlarged.
Taking these into account, we introduce the following weighted trace metric with a given weighting operator $M \in \mathcal{L}_{\geq 0}^1(L^2_{[0,1]})$:
\begin{align*}
	J_{\mathrm{tr}}(S) = \mathrm{tr}[M Q(t_f)].
\end{align*}
Since $M \in \mathcal{L}^1(L^2_{[0,1]})$ and $Q(t_f) \in \mathcal{L}(L^2_{[0,1]})$, 
we have $M Q(t_f) \in \mathcal{L}^1(L^2_{[0,1]})$ and $|J_{\mathrm{tr}}(S)| \leq \| M \|_1 \| Q(t_f) \|_{\mathrm{op}} < \infty$ for any $S \in L^{\infty}_{[0, 1]}$ by~\cite[Theorem 5.6.7]{Dav07}.
The corresponding optimization problem is formulated as follows.

\begin{problem}\label{prob:average}
For $A\in\mathcal{L}(L^2_{[0,1]})$, $P_0 \in \mathcal{L}_{\mathrm{c}}(L^2_{[0,1]})$, $t_f>0$, $p \in (0,1)$, and $M \in \mathcal{L}_{\geq 0}^1(L^2_{[0,1]})$,
find a function $S\in\mathcal{S}_0$ that maximizes $J_{\mathrm{tr}}(S)$.
\end{problem}

As the main result for this formulation, we show the existence and the structure of optimal solutions; see Theorem~\ref{thm:existence_label_invariant} in Section~\ref{subsec:average}.
Furthermore, unlike Problem~\ref{prob:main_limit}, Problem~\ref{prob:average} can assign priorities to eigenspaces rather than individual eigenvector directions.
This allows the controllability performance to be characterized based on the underlying network topology.
(We note that Problem~\ref{prob:main_limit} requires specifying eigenvectors $\{\phi_i\}$, and the performance depends on this choice; see Remark~\ref{rmk:section3_not_invariant} in Section~\ref{sec:graphon}.)
In view of this, we also reformulate Problem~\ref{prob:average} on the graphon space and 
show the H\"{o}lder continuity of the value function; see Theorem~\ref{thm:continuity_V} in Section~\ref{sec:graphon}.

\section{Analysis}\label{sec:analysis_comp}

\subsection{Analysis on Problem~\ref{prob:main_limit}}\label{subsec:priority}
This section presents the theoretical results for Problems~\ref{prob:main_limit} and \ref{prob:average}.
We first analyze Problem~\ref{prob:main_limit}.
Theorem~\ref{thm:convex-existence} shows the existence of optimal solutions to Problem~\ref{prob:convex_finite},
and Theorem~\ref{thm:equivalence} shows the relationship between Problems~\ref{prob:main_finite} and~\ref{prob:convex_finite}.
Finally, Theorem~\ref{thm:convergence} shows the asymptotic behavior of the optimal values and solutions to Problems~\ref{prob:main_finite} and~\ref{prob:convex_finite} as $n$ tends to infinity.

For Problem~\ref{prob:convex_finite}, the following theorem shows the existence of optimal solutions
and a sufficient condition under which any optimal solution satisfies the original sparsity constraint.

\begin{theorem}\label{thm:convex-existence}
Suppose Assumption~\ref{ass:A} holds.
For any $n\in\mathbb{N}$, the following hold:
\begin{enumerate}
	\item There exists an optimal solution to Problem~\ref{prob:convex_finite} that belongs to the set $\mathcal{S}_0$.
	\item Suppose
	\begin{equation}\label{eq:cov-feasible-ass2}
		\mu\left(\left\{ \alpha\in[0,1]: \sum_{i=1}^{n} \frac{\theta_i a_i \phi_i(\alpha)^2}{\sqrt{r_i + f_i(S)}} = w \right\} \right) = 0
	\end{equation}
	holds for any $S \in \mathcal{S}_{1}$ and $w \geq 0$. 
	Then, any optimal solution to Problem~\ref{prob:convex_finite} belongs to the set $\mathcal{S}_0$.
\end{enumerate}
\end{theorem}

\begin{IEEEproof}
We first show the statement 1).
The existence of optimal solutions to Problem~\ref{prob:convex_finite} is shown as follows.
Let us take a sequence $\{ S_{l} \} \subset \mathcal{S}_1$ such that 
$\lim_{l \to \infty} J_n(S_l) = V_n^{(1)}$.
Since the sequence $\{ 2S_{l} - 1 \}$ belongs to the unit ball of $L^\infty_{[0,1]}$ for any $l \in \mathbb{N}$ 
and the unit ball 
of ${L^1_{[0,1]}}^\ast$ is sequentially compact in the weak-star topology of ${L^1_{[0,1]}}^\ast$ by~\cite[Theorem 4.14]{Kna05}, there exist a function $S^\star \in L^\infty_{[0,1]}$ and a subsequence $\{S_{l_k}\}$ such that
$S^\star(\alpha) \in [0, 1]$ almost everywhere and  
\begin{equation}\label{eq:L_inf_weak_star}
	\lim_{k \to \infty} \int_{0}^{1} g(\alpha) S_{l_k}(\alpha) d\alpha 
	= \int_{0}^{1} g(\alpha) S^\star(\alpha) d\alpha
\end{equation}
for any $g \in L^1_{[0,1]}$.
By taking $g = \mathbbm{1}_{[0,1]}$ in~\eqref{eq:L_inf_weak_star}, we have 
\[
	\| S^\star \|_1 
	= \int_{0}^{1} S^\star(\alpha) d\alpha
	= \lim_{k \to \infty} \int_{0}^{1} S_{l_k}(\alpha) d\alpha
	\leq p,
\]
where the last inequality follows from $S_{l_k} \in \mathcal{S}_1$ for any $k$.
Thus, $S^\star \in \mathcal{S}_1$.
Note that for any $i \in \left\llbracket n \right\rrbracket$
we have $a_i \phi_i^2 \in L^1_{[0,1]}$, and hence $\lim_{k\to\infty} f_i(S_{l_k}) = f_i(S^\star)$ from~\eqref{eq:L_inf_weak_star}.
This gives
\begin{align*}
	J_n(S^\star) = \lim_{k \to \infty} J_n(S_{l_k}) = V_n^{(1)},
\end{align*}
which implies that $S^\star$ is an optimal solution to Problem~\ref{prob:convex_finite}.

We next show that there exists an optimal solution to Problem~\ref{prob:convex_finite} that belongs to $\mathcal{S}_0$.
Let $S^\star \in \mathcal{S}_1$ be an optimal solution to Problem~\ref{prob:convex_finite}.
Define a function $\Phi: [0, 1] \to \mathbb{R}^{n+1}$ by 
$\Phi(\alpha) = [1, a_1 \phi_1(\alpha)^2, \dots, a_n \phi_n(\alpha)^2]^\top$.
Since $a_i \phi_i^2 \in L^1_{[0, 1]}$ for all $i \in \left\llbracket n \right\rrbracket$, from~\cite[Theorem 8.2]{HerLas} there exists a function $\tilde{S}$ satisfying $\tilde{S}(\alpha)\in\{0, 1\}$ for all $\alpha \in [0, 1]$ and 
\begin{equation} \label{eq:bang-bang}
	\int_{0}^{1} \Phi(\alpha) S^\star(\alpha) d\alpha
	= \int_{0}^{1} \Phi(\alpha) \tilde{S}(\alpha) d\alpha.
\end{equation}
Note that $\| S \|_1 = \| S \|_0$
for any $S\in L^\infty_{[0, 1]}$ satisfying $S(\alpha)\in\{0, 1\}$ almost everywhere.
Hence, $\| \tilde{S} \|_0 = \| \tilde{S} \|_1 = \| S^\star \|_1 \leq p$,
where the second relation follows from~\eqref{eq:bang-bang}
and the third relation follows from $S^\star \in \mathcal{S}_1$.
Thus, $\tilde{S} \in \mathcal{S}_0$.
From~\eqref{eq:bang-bang}, we also have $J_n(\tilde{S}) = J_n(S^\star)=V_n^{(1)}$.
This implies that $\tilde{S}$ is an optimal solution to Problem~\ref{prob:convex_finite}.

We next show the statement 2).
Note that for any $S\in\mathcal{S}_1$, the value $\|S\|_{1}$ is equal to the final state $y(1)$ of the system
$\dot{y}(\alpha) = S(\alpha)$
with $y(0)=0$, and $f_i(S)$ is equal to the final state $z_i(1)$ of the system 
\begin{equation}\label{eq:dynamics_zi_fi}
	\dot{z_i}(\alpha) = a_i \phi_i(\alpha)^2 S(\alpha)
\end{equation}
with $z_i(0)=0$.
Define $\xi(\alpha) = [y(\alpha), z_1(\alpha), \dots, z_n(\alpha)]^{\top}\in\mathbb{R}^{n+1}$ for $\alpha\in[0,1]$.
Then, Problem~\ref{prob:convex_finite} is equivalently expressed as the following optimal control problem:
\begin{equation}\label{prob:convex-finite-2}
\begin{aligned}
	\begin{split}
	& \underset{S}{\text{minimize}}
	& & L(\xi(1)) \\
	& \text{subject to}
	& & \dot{\xi}(\alpha) = \Phi(\alpha) S(\alpha), \quad \xi(0) = 0,\quad \xi_{1}(1) \leq p, \\
	& & & S(\alpha) \in [0, 1] \quad \mbox{a.e.~} \alpha\in[0, 1],
	\end{split}
\end{aligned}
\end{equation}
where 
$L(\xi) = - \sum_{i=1}^{n} \theta_i \sqrt{r_i + \xi_{i+1}(1)}$.

From the statement~1), we take any optimal control $S^{\star}$ to the problem~\eqref{prob:convex-finite-2} and denote by $\xi^{\star}$ the corresponding state.
Then, it follows from Pontryagin's maximum principle~\cite[Theorem 22.2]{Cla13} that 
there exist constants $\eta \in \{0, 1\}$ and $\nu \in \mathbb{R}^{n+1}$ satisfying the following conditions:
\begin{align}
	& (\eta, \nu) \neq 0, \label{eq:nontrivial_cond}\\
	& -\nu \in \eta \nabla L(\xi^\star(1)) + N_{E}^{L} (\xi^\star(1)), \label{eq:trans_cond}\\
	& S^\star(\alpha) \in \argmax_{S\in[0, 1]} \gamma(\alpha) S  \quad \mbox{a.e.~} \alpha \in [0, 1], \label{eq:max_cond}
\end{align}
where 
$E = \{\xi \in \mathbb{R}^{n+1}: \xi_{1} \leq p\}$, 
$N_{E}^{L} (\xi^\star(1))$ is the limiting normal cone to $E$ at $\xi^\star(1)$,
and $\gamma(\alpha) = \nu^\top \Phi(\alpha)$.

We here claim that $\eta=1$.
Indeed, if $\eta=0$, then it follows from \cite[Lemma~1]{IkeKas22} and \eqref{eq:trans_cond} that
\begin{align}
	&\nu_1 (\xi_{1}^{\star}(1) - p) = 0, \label{eq:eta0_NEL_1}\\
	&\nu_1 \leq 0, \label{eq:eta0_NEL_2}\\
	&\nu_{i} = 0 \quad \forall i \in \left\{ 2, 3, \dots, n+1 \right\}. \label{eq:eta0_NEL_3}
\end{align}
From~\eqref{eq:nontrivial_cond}, \eqref{eq:eta0_NEL_2}, and \eqref{eq:eta0_NEL_3}, we have $\nu_1 < 0$.
Then, we have $\gamma(\alpha)=\nu_1<0$, and hence $S^\star(\alpha)=0$ almost everywhere by~\eqref{eq:max_cond}.
This implies $\xi_{1}^\star(1)=0$ by the dynamics $\dot{\xi}_{1} = S$ with $\xi_{1}(0)=0$.
Then, we have 
$\nu_1 (\xi_{1}^{\star}(1) - p) = - \nu_1 p > 0$,
which contradicts to \eqref{eq:eta0_NEL_1}.
Thus, $\eta=1$.
From~\eqref{eq:trans_cond}, we have
\begin{align}
	&\nu_1 (\xi_{1}^{\star}(1) - p) = 0, \label{eq:eta1_NEL_1}\\
	&\nu_1 \leq 0, \label{eq:eta1_NEL_2}\\
	&\nu_{i+1} = \frac{\theta_i}{2\sqrt{r_i + \xi_{i+1}^\star(1)}} \quad \forall i \in \left\llbracket n \right\rrbracket, \label{eq:eta1_NEL_3}
\end{align}
where \eqref{eq:eta1_NEL_3} follows from 
\[
	\nabla L(\xi) = -\frac{1}{2}
	\left[
		0, ~ \frac{\theta_1}{\sqrt{r_1 + \xi_{2}}}, ~ \dots, ~ \frac{\theta_n}{\sqrt{r_n + \xi_{n+1}}} 
	\right]^\top
\]
for any $\xi \in \mathbb{R}_{\geq 0}^{n+1}$.

From~\eqref{eq:max_cond}, we have
\begin{align}
\begin{split}\label{eq:max}
	S^{\star}(\alpha) 
	\in \argmax_{S\in [0, 1]} \gamma(\alpha) S
	\subset \begin{cases}
		\{1\}, & \mbox{if~} \gamma(\alpha)>0\\
		\{0\}, & \mbox{if~} \gamma(\alpha)<0\\
		[0, 1], & \mbox{if~} \gamma(\alpha)=0
	\end{cases}
\end{split}
\end{align}
almost everywhere.
Note that
\begin{align*}
	\gamma(\alpha) 
	&= \nu_1 + \sum_{i=1}^{n} \nu_{i+1} a_i \phi_i(\alpha)^2 
	= \nu_1 + \sum_{i=1}^{n} \frac{\theta_i a_i \phi_i(\alpha)^2}{2 \sqrt{r_i + f_{i}(S^\star)}},
\end{align*}
where the second equality follows from~\eqref{eq:eta1_NEL_3} and~\eqref{eq:dynamics_zi_fi}.
It follows from \eqref{eq:eta1_NEL_2} and the assumption~\eqref{eq:cov-feasible-ass2} that we have $\mu(\{\alpha \in [0, 1]: \gamma(\alpha)=0\})=0$.
Then, $S^\star(\alpha) \in \{0, 1\}$ almost everywhere, and we have
$\|S^\star\|_0 = \|S^\star\|_1 \leq p$,
where 
the second relation follows from $S^\star \in \mathcal{S}_1$.
This implies $S^\star\in\mathcal{S}_0$. 
\end{IEEEproof}

\begin{rmk}
The Fr\'{e}chet derivative $J_n'(S)$ of $J_n$ at $S$ is given by
\[
	\left[ J_n'(S) \right] h = \int_{0}^{1} g_S(\alpha) h(\alpha) d\alpha, \quad
	g_S(\alpha) = \sum_{i=1}^{n} \frac{\theta_i a_i \phi_i(\alpha)^2}{2\sqrt{r_i + f_i(S)}}
\]
for any $h \in L_{[0,1]}^{\infty}$.
Hence, informally speaking, the condition~\eqref{eq:cov-feasible-ass2} excludes flat regions of the density $g_S$ for any $S \in \mathcal{S}_1$.
\end{rmk}

We here provide another sufficient condition for any optimal solution to Problem~\ref{prob:convex_finite} to satisfy the sparsity constraint, 
especially when the eigenvectors are analytic.
This result will be used in the numerical example; see Section~\ref{subsec:ex1}.

\begin{proposition}\label{prop:convex-feasible-example}
Suppose Assumption~\ref{ass:A} holds.
Let $\{i_1,i_2, \dots, i_l\} = \{ i \in \left\llbracket n \right\rrbracket: \theta_i>0 \}$. 
If 
$\phi_{i_k}$ is analytic for all $k \in \left\llbracket l \right\rrbracket$,
and
$\left\{ \phi_{i_1}^2 - \mathbbm{1}_{[0,1]}, \phi_{i_2}^2 - \mathbbm{1}_{[0,1]}, \dots, \phi_{i_l}^2 - \mathbbm{1}_{[0,1]} \right\} \backslash \{0\}$ is linearly independent and is not empty, 
then any optimal solution $S^\star$ to Problem~\ref{prob:convex_finite} satisfies $S^\star\in\mathcal{S}_0$.
\end{proposition}

\begin{IEEEproof}
Let $S^{\star}$ be any optimal solution to Problem~\ref{prob:convex_finite}.
From~\eqref{eq:max} in the proof of Theorem~\ref{thm:convex-existence},
if the set $\Gamma = \{\alpha\in(0,1): \gamma(\alpha) = 0 \}$
is shown to be null, then we have $S^\star(\alpha)\in\{0, 1\}$ almost everywhere.
This implies that $S^\star \in \mathcal{S}_0$ from $\|S^\star\|_0=\|S^\star\|_1\leq p$, and the proof is completed.

To show $\mu(\Gamma)=0$, we suppose $\mu(\Gamma)>0$ and show that this leads a contradiction.
Since we have 
\begin{equation}\label{eq:prop_gamma}
	\gamma(\alpha) 
	= \nu_1 + \sum_{i=1}^{n} \frac{\theta_i a_i \phi_i(\alpha)^2}{2 \sqrt{r_i + f_{i}(S^\star)}}
	= \nu_1 + \sum_{k=1}^{l} \frac{\theta_{i_k} a_{i_k} \phi_{i_k}(\alpha)^2}{2 \sqrt{r_{i_k} + f_{i_k}(S^\star)}}
\end{equation}
and $\phi_{i_k}$ is analytic for all $k \in \left\llbracket l \right\rrbracket$,
$\gamma$ is also analytic \cite{Kra02}.
Hence, we have
$\gamma(\alpha)=0$ for all $\alpha \in (0, 1)$.
Then, we have
\begin{align*}
	0 
	= \int_{0}^{1} \gamma(\alpha) d\alpha
	= \nu_1 + \sum_{k=1}^{l} \frac{\theta_{i_k} a_{i_k} }{2 \sqrt{r_{i_k} + f_{i_k}(S^\star)}}.
\end{align*}
Combined with~\eqref{eq:prop_gamma}, this implies that we have
\begin{equation}\label{eq:prop_theta_phi}
	\sum_{k=1}^{l} \frac{\theta_{i_k} a_{i_k} }{\sqrt{r_{i_k} + f_{i_k}(S^\star)}} \left( \mathbbm{1}_{[0,1]}(\alpha) - \phi_{i_k}(\alpha)^2 \right) = 0
\end{equation}
almost everywhere.
When 
\[
	0 \not\in\left\{ \phi_{i_1}^2 - \mathbbm{1}_{[0,1]}, \phi_{i_2}^2 - \mathbbm{1}_{[0,1]}, \dots, \phi_{i_l}^2 - \mathbbm{1}_{[0,1]} \right\},
\] 
then~\eqref{eq:prop_theta_phi} gives $\theta_{i_k} =0$ for all $k\in\left\llbracket l \right\rrbracket$
by the linear independence of $\left\{ \phi_{i_1}^2 - \mathbbm{1}_{[0,1]}, \phi_{i_2}^2 - \mathbbm{1}_{[0,1]}, \dots, \phi_{i_l}^2 - \mathbbm{1}_{[0,1]} \right\}$
and $a_{i_k}/ \sqrt{r_{i_k} + f_{i_k}(S^\star)} > 0$ for all $k \in \left \llbracket l \right \rrbracket$.
When there exists a nonempty set $\Omega \subset \left\llbracket l \right\rrbracket$ such that $\phi_{i_{k}}^2 - \mathbbm{1}_{[0,1]}=0$ for $k \in \Omega$,
then~\eqref{eq:prop_theta_phi} similarly gives $\theta_{i_k} = 0$ for all $k \in \left\llbracket l \right\rrbracket \backslash \Omega$.
Thus, in either case, we obtain a contradiction to the definition of $\{i_1, i_2, \dots, i_l\}$.
Hence, we have $\mu(\Gamma)=0$.
\end{IEEEproof}

We next show the relationship between Problems~\ref{prob:main_finite} and~\ref{prob:convex_finite}.

\begin{theorem}\label{thm:equivalence}
Suppose Assumption~\ref{ass:A} holds.
Let $\mathcal{S}_0^\star$ and $\mathcal{S}_1^\star$ denote the sets of all optimal solutions to Problems~\ref{prob:main_finite} and~\ref{prob:convex_finite}, respectively.
Then, for any $n\in\mathbb{N}$, the following hold:
\begin{enumerate}
	\item The set $\mathcal{S}_0^\star$ is not empty.
	\item We have $\mathcal{S}_0^\star = \mathcal{S}_1^\star \cap \mathcal{S}_0$. 
		In particular, when $\mathcal{S}_1^\star \subset \mathcal{S}_0$, we have $\mathcal{S}_0^\star = \mathcal{S}_1^\star$.
	\item We have $V_n^{(0)} = V_n^{(1)}$.
\end{enumerate}
\end{theorem}

\begin{IEEEproof}
From Theorem~\ref{thm:convex-existence}, the set $\mathcal{S}_1^\star \cap \mathcal{S}_0$ is not empty.
Then, take any $S_1 \in \mathcal{S}_1^\star \cap \mathcal{S}_0$.
We have 
\begin{align}\label{eq:equiv_1}
\begin{split}
	J_n(S_1) 
	= V_n^{(1)} 
	\geq V_n^{(0)} 
	\geq J_n(S_1),
\end{split}
\end{align}
where the relations follow from $S_1 \in \mathcal{S}_1^\star$,
$\mathcal{S}_0 \subset \mathcal{S}_1$,
and $S_1 \in \mathcal{S}_0$, respectively.
Hence, $J_n(S_1) =V_n^{(1)} = V_n^{(0)}$, which implies $S_1 \in \mathcal{S}_0^\star$.
Thus, $\mathcal{S}_0^\star$ is not empty, and $\mathcal{S}_1^\star \cap \mathcal{S}_0 \subset \mathcal{S}_0^\star$.

Next, we take any $S_0 \in \mathcal{S}_0^\star$.
From $\mathcal{S}_0^\star \subset \mathcal{S}_0$, we have $S_0 \in \mathcal{S}_0$.
From~\eqref{eq:equiv_1}, we also have $J_n(S_0) = V_n^{(0)} = J_n(S_1)$.
From $S_0 \in \mathcal{S}_0\subset \mathcal{S}_1$, we have $S_0 \in \mathcal{S}_1^\star$.
Thus, $\mathcal{S}_0^\star \subset \mathcal{S}_1^\star \cap \mathcal{S}_0$.

Finally, when $\mathcal{S}_1^\star \subset \mathcal{S}_0$, we have
$\mathcal{S}_0^\star = \mathcal{S}_1^\star \cap \mathcal{S}_0 = \mathcal{S}_1^\star$.
\end{IEEEproof}

We finally show the asymptotic performance of the solutions to Problems~\ref{prob:main_finite} and~\ref{prob:convex_finite} as the number $n$ tends to infinity.
In particular, by Theorem~\ref{thm:equivalence}, the statements~2) and ~3) below state that an approximate solution to Problem~\ref{prob:main_limit} can be obtained by solving 
Problem~\ref{prob:convex_finite} under the conditions given in~\eqref{eq:cov-feasible-ass2} or Proposition~\ref{prop:convex-feasible-example}.

\begin{theorem}\label{thm:convergence}
Suppose Assumption~\ref{ass:A} holds.
The following hold:
\begin{enumerate}
	\item For any $k \in \{0, 1\}$, we have $\displaystyle\lim_{n\to\infty} V_n^{(k)} = V^{(k)}$.
	\item We have $V^{(0)} = V^{(1)}$.
	\item For any $k \in \{0, 1\}$ and any $n \in \mathbb{N}$, let $S_n^{(k)} \in \argmax_{S \in \mathcal{S}_{k}} J_n(S)$. 
	Then, for any $k \in \{0, 1\}$, we have $\displaystyle\lim_{n\to\infty} J(S_n^{(k)}) = V^{(k)}$.
\end{enumerate}
\end{theorem}

\begin{IEEEproof}
We first show the statement~1).
Fix any $k\in\{0, 1\}$, and take any $\varepsilon>0$.
Then, there exists $\hat{S} \in \mathcal{S}_{k}$ such that 
$V^{(k)} - \varepsilon < J(\hat{S}) \leq V^{(k)}$.
Also, there exists $N \in \mathbb{N}$ such that 
$J(\hat{S}) - J_n(\hat{S}) < \varepsilon$
whenever $n \geq N$.
Then, 
\[
	V^{(k)} - \varepsilon < J(\hat{S}) < J_n(\hat{S}) + \varepsilon \leq V_n^{(k)} + \varepsilon.
\]
Hence, we have
$0 \leq V^{(k)} - V_n^{(k)} < 2 \varepsilon$
whenever $n \geq N$, which implies the result.

The statement~2) follows from the statement~1) and Theorem~\ref{thm:equivalence}, i.e.,
\[V^{(0)} 
= \lim_{n \to \infty} V_n^{(0)} 
= \lim_{n \to \infty} V_n^{(1)} 
= V^{(1)}.\]

We finally show the statement~3).
Fix any $k\in\{0, 1\}$.
Note that the function $S_n^{(k)}$ exists for any $n\in\mathbb{N}$ from Theorem~\ref{thm:convex-existence} (for $k=1$) or Theorem~\ref{thm:equivalence} (for $k=0$).
Take any $\varepsilon>0$.
Then, there exists $N \in \mathbb{N}$ such that 
$\sum_{i>n} \theta_i < \varepsilon$
whenever $n \geq N$.
For any $i \in \mathbb{N}$, we have
\begin{equation}
\begin{aligned}\label{eq:di_uniform_bound_1}
\begin{split}
	e^{-2 \lambda_i t_f } (\phi_i, Q_0 \phi_i)  
	\leq e^{-2t_f \inf_{i\in\mathbb{N}}\lambda_i} \sup_{\| x \|_2 = 1}(x, Q_0 x) 
	\leq e^{2t_f \| A\|_{\mathrm{op}}} \|Q_0\|_{\mathrm{op}},
\end{split}
\end{aligned}
\end{equation}
where the second relation follows from~\cite[Lemma A.4.14]{CurZwa20}.
For any $S$ such that $S(\alpha) \in [0,1]$ we have
\begin{equation}\label{eq:di_uniform_bound_2}
	f_i(S)
	\leq \sup_{i \in \mathbb{N}} a_i \| \phi_i^2\|_1 \| S \|_{\infty}
	\leq \sup_{i \in \mathbb{N}} a_i.
\end{equation}
From~\eqref{eq:di_uniform_bound_1} and \eqref{eq:di_uniform_bound_2}, we have
\[
	d_i(S_n^{(k)}) \leq \sqrt{e^{2t_f \| A\|_{\mathrm{op}}} \|Q_0\|_{\mathrm{op}} + \sup_{i \in \mathbb{N}} a_i} < \infty
\]
for any $i, n \in \mathbb{N}$,
where $d_i(S_n^{(k)})$ denotes the quantity obtained from~\eqref{eq:di} by setting $S=S_n^{(k)}$.
Hence, for any $n \geq N$, we have
\begin{align*}
	0 \leq \sum_{i>n} \theta_i d_i(S_n^{(k)}) \leq  \varepsilon \sqrt{e^{2t_f \| A\|_{\mathrm{op}}} \|Q_0\|_{\mathrm{op}} + \sup_{i \in \mathbb{N}} a_i},
\end{align*}
which implies that
$\lim_{n \to \infty} \sum_{i>n} \theta_i d_i(S_n^{(k)}) = 0$.
Hence, 
\begin{align*}
	\lim_{n\to\infty} J(S_n^{(k)}) 
	= \lim_{n \to \infty} V_n^{(k)} + \lim_{n \to \infty} \sum_{i>n} \theta_i d_i(S_n^{(k)}) 
	= V^{(k)},
\end{align*}
where the second equality follows from the statement~1).
\end{IEEEproof}

\begin{rmk}
Compared with recent works on optimal control of infinite-dimensional systems~\cite{GaoCai20,IkeNag26}, our approach has two distinct features.
First, 
while the existing studies focus on the design of the control input, we optimize the control operator (specifically, the function $S$).
Second, 
the existing studies derive approximate solutions for finite-dimensional systems from optimal solutions for the limiting infinite-dimensional systems. 
In contrast, we directly derive approximate solutions to the infinite-dimensional actuator placement problem, without using approximate finite-dimensional systems.
\end{rmk}

\subsection{Analysis on Problem~\ref{prob:average}}\label{subsec:average}

We next analyze Problem~\ref{prob:average}.
We show the existence of optimal solutions
and characterize their structure. 

\begin{theorem}\label{thm:existence_label_invariant}
The following hold.
\begin{enumerate}

	\item Let $\iota_i \geq 0$ be the eigenvalues of $M \in \mathcal{L}_{\geq 0}^1(L^2_{[0,1]})$,
	and let $\upsilon_i \in L^2_{[0, 1]}$ be the corresponding eigenvectors that form an orthonormal basis of $L^2_{[0, 1]}$.
	Define 
	\begin{align*}
		&K(\alpha) = \int_{0}^{t_f} \sum_{i=1}^{\infty} \iota_i { \left[ e^{-A' \tau} \upsilon_i \right](\alpha)}^2 d\tau,\\
		&\Omega_1(\omega) = \{ \alpha \in [0, 1]: K(\alpha) > \omega\},\\
		&\Omega_2(\omega) = \{ \alpha \in [0, 1]: K(\alpha) = \omega\},\\
		&\omega^\star = \sup \{ \omega \in \mathbb{R}: \mu(\Omega_1(\omega)) > p \}.
	\end{align*}
	Then, it holds that 
	\begin{equation}\label{eq:threshold_greedy}
		\mu(\Omega_1(\omega^\star)) 
		\leq p
		\leq \mu(\Omega_1(\omega^\star)) + \mu(\Omega_2(\omega^\star)),
	\end{equation}
	$\omega^\star \in [0, \| K \|_1 / p]$, and for any $q \in [0, p - \mu(\Omega_1(\omega^\star))]$ there exists a measurable set $\Omega_3 \subset \Omega_2(\omega^\star)$ satisfying $\mu(\Omega_3) = q$.

	\item There exists at least one optimal solution to Problem~\ref{prob:average}.
	Furthermore, a function $S^\star \in \mathcal{S}_0$ is an optimal solution to Problem~\ref{prob:average} if and only if 
	there exists a measurable set $\Omega_3 \subset \Omega_2(\omega^\star)$ such that
	\begin{equation}\label{eq:structure_solution_label}
		S^\star(\alpha) 
		= \mathbbm{1}_{\Omega_1(\omega^\star) \cup \Omega_3} (\alpha)
	\end{equation}
	for almost all $\alpha \in [0, 1]$ and
	\begin{equation}\label{eq:Omega_3}
	\begin{cases}
		\mu(\Omega_1(\omega^\star)) + \mu(\Omega_3) = p, & \mbox{if~} \omega^\star > 0, \\
		\mu(\Omega_1(\omega^\star)) + \mu(\Omega_3) \leq p, & \mbox{if~} \omega^\star = 0.
	\end{cases}
	\end{equation}
\end{enumerate}
\end{theorem}

\begin{IEEEproof}
We first show the statement~1). 
Note that $\mu(\Omega_1(\omega))=1>p$ for any $\omega < 0$, since $K(\alpha) \geq 0$ almost everywhere.
Hence, the set $\{ \omega \in \mathbb{R}: \mu(\Omega_1(\omega)) > p \}$ is not empty.
Note also that from $K \in L^1_{[0, 1]}$ and $\mu(\Omega_1(\omega)) \leq \| K \|_1 / \omega$ for any $\omega>0$, 
we have 
$\{ \omega \in \mathbb{R}: \mu(\Omega_1(\omega)) > p \} \subset ( -\infty, \| K \|_1/p ]$.
Thus, $\omega^\star \in [0, \| K \|_1/p]$.
To show the first inequality in~\eqref{eq:threshold_greedy}, we take any sequence $\{ \omega_n \} \subset \mathbb{R}$ such that 
$\omega_{n+1} \leq \omega_n$ for all $n \in \mathbb{N}$, 
$\omega_n > \omega^\star$ for all $n \in \mathbb{N}$, 
and $ \omega_n \to \omega^\star$ as $n \to \infty$.
Then, $\Omega_1(\omega_{n}) \subset \Omega_1(\omega_{n+1})$ for all $n \in \mathbb{N}$ and $\cup_{n \geq 1} \Omega_1(\omega_{n}) = \Omega_1(\omega^\star)$.
Hence, $\mu(\Omega_1(\omega^\star)) = \lim_{n \to \infty} \mu(\Omega_1(\omega_n))$ by~\cite[Theorem 1.19]{Rud}.
Since $\mu(\Omega_1(\omega_n)) \leq p$, we have $\mu(\Omega_1(\omega^\star)) \leq p$.
We next show the second inequality in~\eqref{eq:threshold_greedy}.
By the definition of $\omega^\star$, there exists a sequence $\{ \omega_n \} \subset \mathbb{R}$ such that 
$\mu(\Omega_1(\omega_{n})) > p$ for all $n \in \mathbb{N}$,
$\omega_{n} \leq \omega_{n+1}$ for all $n \in \mathbb{N}$, 
$\omega_n < \omega^\star$ for all $n \in \mathbb{N}$, 
and $ \omega_n \to \omega^\star$ as $n \to \infty$.
Then, $\Omega_1(\omega_{n+1}) \subset \Omega_1(\omega_{n})$ for all $n \in \mathbb{N}$ and $\cap_{n \geq 1} \Omega_1(\omega_{n}) = \Omega_1(\omega^\star) \cup \Omega_2(\omega^\star)$.
Hence, 
\begin{align*}
	\mu(\Omega_1(\omega^\star)) + \mu(\Omega_2(\omega^\star)) 
	= \mu(\Omega_1(\omega^\star) \cup \Omega_2(\omega^\star)) 
	= \lim_{n \to \infty} \mu(\Omega_1(\omega_n)) 
	\geq p
\end{align*}
by~\cite[Theorem 1.19]{Rud}.
Thus, \eqref{eq:threshold_greedy} holds.
Finally, if $\mu(\Omega_1(\omega^\star)) < p$, then we have $0 < p-\mu(\Omega_1(\omega^\star)) \leq \mu(\Omega_2(\omega^\star))$ from~\eqref{eq:threshold_greedy}.
The function $g(\beta) = \mu([0, \beta] \cap \Omega_2(\omega^\star)) = \int_{0}^{\beta} \mathbbm{1}_{\Omega_2(\omega^\star)}(\alpha) d\alpha$ is continuous on $[0, 1]$, with $g(0)=0$ and $g(1)=\mu(\Omega_2(\omega^\star))$.
Hence, for any $q \in [0, p - \mu(\Omega_1(\omega^\star))] \subset [g(0), g(1)]$ there exists $\beta_q \in [0,1]$ such that $g(\beta_q) = q$ by the intermediate value theorem.
This implies that $\Omega_3 = [0, \beta_q] \cap \Omega_2(\omega^\star)$ satisfies 
$\Omega_3 \subset \Omega_2(\omega^\star)$ and $\mu(\Omega_3) =  q$.
On the other hand, if $\mu(\Omega_1(\omega^\star)) = p$, then we simply take $\Omega_3 = \emptyset$.

We next show the statement~2).
To this end, we note that the cost function is written as 
$J_\mathrm{tr}(S) = c_{\mathrm{tr}} + \int_{0}^{1} K(\alpha) S(\alpha) d\alpha$
for any $S \in \mathcal{S}_0$, where $c_{\mathrm{tr}} \in \mathbb{R}$ is a constant.
Indeed, we have
\begin{align*}
	&\mathrm{tr}\left[ M \int_{0}^{t_f} e^{-A\tau} B_S B_S' e^{-A' \tau} d\tau \right]\\
	&= \sum_{i=1}^{\infty} \left( M \int_{0}^{t_f} e^{-A\tau} B_S e^{-A'\tau} d\tau \upsilon_i, \upsilon_i \right)\\
	&= \sum_{i=1}^{\infty} \int_{0}^{t_f} \iota_i \left( B_S e^{-A'\tau} \upsilon_i, e^{-A'\tau} \upsilon_i \right) d\tau \\
	&= \int_{0}^{t_f} \sum_{i=1}^{\infty} \iota_i \left( B_S e^{-A'\tau} \upsilon_i, e^{-A'\tau} \upsilon_i \right) d\tau \\
	&= \int_{0}^{t_f} \left( \int_{0}^{1} \sum_{i=1}^{\infty} \iota_i S(\alpha) { \left[e^{-A'\tau} \upsilon_i\right](\alpha)}^2 d\alpha \right) d\tau \\
	&= \int_{0}^{1} K(\alpha) S(\alpha) d\alpha
\end{align*}
for any $S \in \mathcal{S}_0$, 
where the third and fourth equalities follow from~\cite[Theorem 1.38]{Rud},
and the last equality follows from~\cite[Theorem I.21]{ReeSim81}.

We first show that $S^\star$ given by~\eqref{eq:structure_solution_label} is an optimal solution to Problem~\ref{prob:average}.
Note that 
the existence of the set $\Omega_3 \subset \Omega_2(\omega^\star)$ satisfying~\eqref{eq:Omega_3} is guaranteed by the statement~1) and we have $S^\star \in \mathcal{S}_0$.
Fix any $S \in \mathcal{S}_0$, and define sets $E_1 = \{\alpha \in [0, 1]: S^\star(\alpha) > S(\alpha)\}$ and $E_2 = \{\alpha \in [0, 1]: S^\star(\alpha) < S(\alpha)\}$.
Note that
$S^\star(\alpha)=1$ on $E_1$ and
$S^\star(\alpha)=0$ on $E_2$.
It follows that
\begin{align*}
	&E_1 \subset \Omega_1(\omega^\star) \cup \Omega_3 \subset \Omega_1(\omega^\star) \cup \Omega_2(\omega^\star),\\
	&E_2 \subset [0, 1] \backslash (\Omega_1(\omega^\star) \cup \Omega_3) \subset [0, 1] \backslash \Omega_1(\omega^\star).
\end{align*}
These imply $K(\alpha) \geq \omega^\star$ on $E_1$ and $K(\alpha) \leq \omega^\star$ on $E_2$.
Note also that, from the binary constraint in $\mathcal{S}_0$,
the function $S^\star - S$ takes the value $1$ on $E_1$, the value $-1$ on $E_2$, and the value $0$ on $[0, 1] \backslash (E_1 \cup E_2)$.
Thus, when $\omega^\star > 0$, we have
\begin{align*}
	\int_{0}^{1} K(\alpha) (S^\star(\alpha) - S(\alpha)) d\alpha
	&= \int_{E_1} K(\alpha) d\alpha - \int_{E_2} K(\alpha) d\alpha
	\geq \omega^\star \mu(E_1) - \omega^\star \mu(E_2)\\
	&= \omega^\star \int_{0}^{1} (S^\star(\alpha) - S(\alpha)) d\alpha
	= \omega^\star (\| S^\star \|_0 - \| S \|_0 )
	\geq 0,
\end{align*}
where the last inequality follows from $\| S^\star \|_0 = p$ and $S \in \mathcal{S}_0$.
This implies $J_\mathrm{tr}(S^\star) \geq J_\mathrm{tr}(S)$,
and $S^\star$ is an optimal solution to Problem~\ref{prob:average}.
Also, when $\omega^\star = 0$, we have
\begin{align*}
	\int_{0}^{1} K(\alpha) (S^\star(\alpha) - S(\alpha)) d\alpha
	= \int_{E_1} K(\alpha) d\alpha - \int_{E_2} K(\alpha) d\alpha
	\geq 0,
\end{align*}
and hence $S^\star$ is an optimal solution to Problem~\ref{prob:average}.

%
We next show that for any optimal solution $S^\star$ to Problem~\ref{prob:average}, 
there exists a measurable set $\Omega_3 \subset \Omega_2(\omega^\star)$ that satisfies~\eqref{eq:structure_solution_label} and~\eqref{eq:Omega_3}.
Take any optimal solution $S^\star$ to Problem~\ref{prob:average}.

We first show that $S^\star(\alpha) = 1$ for almost all $\alpha \in \Omega_1(\omega^\star)$. 
Without loss of generality, we consider the case where $\mu(\Omega_1(\omega^\star)) > 0$.
Put 
\begin{align*}
	&E_1 = \Omega_1(\omega^\star) \cap \{\alpha \in [0, 1]: S^\star(\alpha) = 0\},\\
	&E_2 = \left([0, 1] \backslash \Omega_1(\omega^\star)\right) \cap \{\alpha \in [0, 1]: S^\star(\alpha) = 1\}.
\end{align*}
To show $\mu(E_1) = 0$, let us suppose $\mu(E_1) > 0$ and show that this leads to a contradiction.
When $\mu(E_2) > 0$, there exist sets $F_1 \subset E_1$ and $F_2 \subset E_2$ such that $\mu(F_1) = \mu(F_2) > 0$.
Then, we take $\tilde{S} = S^\star + \mathbbm{1}_{F_1} - \mathbbm{1}_{F_2}$.
Note that $\tilde{S} \in \mathcal{S}_0$, since we have $\tilde{S}(\alpha) \in \{0, 1\}$ on $[0, 1]$ and $\| \tilde{S} \|_0 = \| S^\star \|_0 \leq p$.
We have
\begin{align*}
	\int_{0}^{1} K(\alpha) (\tilde{S}(\alpha) - S^\star(\alpha)) d\alpha
	= \int_{F_1} K(\alpha) d\alpha - \int_{F_2} K(\alpha) d\alpha 
	> \omega^\star \left( \mu(F_1) - \mu(F_2) \right)
	= 0,
\end{align*}
which contradicts to that $S^\star$ is optimal.
When $\mu(E_2) = 0$, we take $\tilde{S} = \mathbbm{1}_{\Omega_1(\omega^\star)}$.
Then, we have
\begin{align*}
	\int_{0}^{1} K(\alpha) (\tilde{S}(\alpha) - S^\star(\alpha)) d\alpha
	= \int_{E_1} K(\alpha) d\alpha
	> \omega^\star \mu(E_1) \geq 0,
\end{align*}
which contradicts to that $S^\star$ is optimal.
Thus, $\mu(E_1) = 0$.

We next show that $S^\star(\alpha) = 0$ for almost all $\alpha \in [0, 1] \backslash (\Omega_1(\omega^\star) \cup \Omega_2(\omega^\star))$. 
Put
\begin{align*}
	&E_3 = \left([0, 1] \backslash \left(\Omega_1(\omega^\star) \cup \Omega_2(\omega^\star)\right) \right) \cap \{\alpha \in [0, 1]: S^\star(\alpha) = 1\},\\
	&E_4 = \left(\Omega_1(\omega^\star) \cup \Omega_2(\omega^\star)\right) \cap \{\alpha \in [0, 1]: S^\star(\alpha) = 0\}.
\end{align*}
Let us suppose $\mu(E_3) > 0$ and show that this leads to a contradiction.
Note that $0 < \mu(E_3) \leq \mu(E_4)$, since we have
\begin{align*}
	\mu(E_5) + \mu(E_3)
	= \| S^\star \|_0 
	\leq p
	\leq \mu(E_5) + \mu(E_4),
\end{align*}
where
$E_5 =  \{\alpha\in[0, 1]: S^\star(\alpha) = 1\} \cap (\Omega_1(\omega^\star) \cup \Omega_2(\omega^\star))$,
and the last inequality follows from~\eqref{eq:threshold_greedy}.
Then, there exist sets $F_3 \subset E_3$ and $F_4 \subset E_4$ such that $\mu(F_3) = \mu(F_4) > 0$.
For $\tilde{S} = S^\star + \mathbbm{1}_{F_4} - \mathbbm{1}_{F_3} \in \mathcal{S}_0$, we have
 \begin{align*}
	\int_{0}^{1} K(\alpha) (\tilde{S}(\alpha) - S^\star(\alpha)) d\alpha
	= \int_{F_4} K(\alpha) d\alpha - \int_{F_3} K(\alpha) d\alpha 
	> \omega^\star \left( \mu(F_4) - \mu(F_3) \right)
	= 0,
\end{align*}
which contradicts to that $S^\star$ is optimal.
Thus, $\mu(E_3) = 0$.

Finally, put $\Omega_3 = \Omega_2(\omega^\star) \cap \{ \alpha \in [0, 1]: S^\star(\alpha) =1\}$.
Then, it follows from $\mu(E_3) = 0$ and $\mu(E_1) = 0$ that
\begin{equation}\label{eq:active_length}
\begin{aligned}
\begin{split}
 	p &\geq \|S^\star\|_0
	= \int_{\Omega_1(\omega^\star)} S^\star(\alpha) d\alpha
	+ \int_{\Omega_2(\omega^\star)} S^\star(\alpha) d\alpha
	= \mu(\Omega_1(\omega^\star)) + \mu(\Omega_3).
\end{split}
\end{aligned}
\end{equation}
Note that if $\omega^\star > 0$, then $\| S^\star \|_0 = p$.
(Indeed, it follows from $\mu(E_3) = 0$ and \eqref{eq:threshold_greedy} that  
$\mu(E_4) + \| S^\star \|_0 = \mu(\Omega_1(\omega^\star) \cup \Omega_2(\omega^\star)) \geq p$.
Hence, if $\| S^\star \|_0 < p$, then $\mu(E_4) \geq p - \| S^\star \|_0 > 0$, and there exists a set $F_5 \subset E_4$ such that $\mu(F_5) = p - \| S^\star \|_0$.
For $\tilde{S} = S^\star + \mathbbm{1}_{F_5} \in \mathcal{S}_0$, we have
 \begin{align*}
	\int_{0}^{1} K(\alpha) (\tilde{S}(\alpha) - S^\star(\alpha)) d\alpha
	= \int_{F_5} K(\alpha) d\alpha 
	\geq \omega^\star \mu(F_5) > 0,
\end{align*}
which contradicts to that $S^\star$ is optimal.
Thus, $\| S^\star \|_0 = p$.) 
Then, we have $\mu(\Omega_1(\omega^\star)) + \mu(\Omega_3) = p$ from~\eqref{eq:active_length}.
\end{IEEEproof}

\section{Actuator Placement on Graphon Space}\label{sec:graphon}

In the previous section, we considered actuator placement problems for a fixed network topology. 
In this section, we investigate how the controllability performance is affected by perturbations of the network topology. 
To this end, we represent the network topology by graphons. 
We begin with a brief introduction of the basic notions of graphons.

\subsection{Graphons}\label{subsec:graphons}
Let $\mathcal{W}$ denote the set of all bounded measurable functions $W: [0,1]^2 \to \mathbb{R}$ such that
$W(\alpha, \beta) = W(\beta, \alpha)$ for all $\alpha, \beta \in [0,1]$.
Define a set
\begin{align*}
	\mathcal{W}_0 = \left\{W\in\mathcal{W}: 
		0 \leq W(\alpha, \beta) \leq 1, \forall (\alpha, \beta) \in [0,1]^2\right\}.
\end{align*}
The elements of $\mathcal{W}_0$ are called {\em graphons}.
For any graphon $W \in \mathcal{W}_0$, 
the value $W(\alpha, \beta)$ can be interpreted as the edge weight between nodes $\alpha$ and $\beta$, and the interval $[0, 1]$ is the node set.
Indeed, graphons generalize labeled graphs in the following sense:
For a labeled graph with a node set $\left\llbracket n \right\rrbracket$ and edge weights $a_{ij}$,
we can obtain a graphon $W$ by setting $W(\alpha, \beta) = a_{ij}$ if $(\alpha, \beta) \in P_i \times P_j$,
where 
$\{P_{i}\}$ are the subintervals of the uniform partition of $[0,1]$.
%
Every graphon $W$ defines a bounded linear operator $T_W \in \mathcal{L}(L^{2}_{[0,1]})$ by
\begin{equation}\label{eq:T_W_def}
	(T_W x)(\alpha) = \int_{0}^{1} W(\alpha, \beta) x(\beta) d\beta.
\end{equation}
Intuitively, the operator $T_W$ plays the same role as the adjacency matrix in finite graphs.

\begin{figure}[t]
	\centering
	\includegraphics[width=0.493\linewidth]{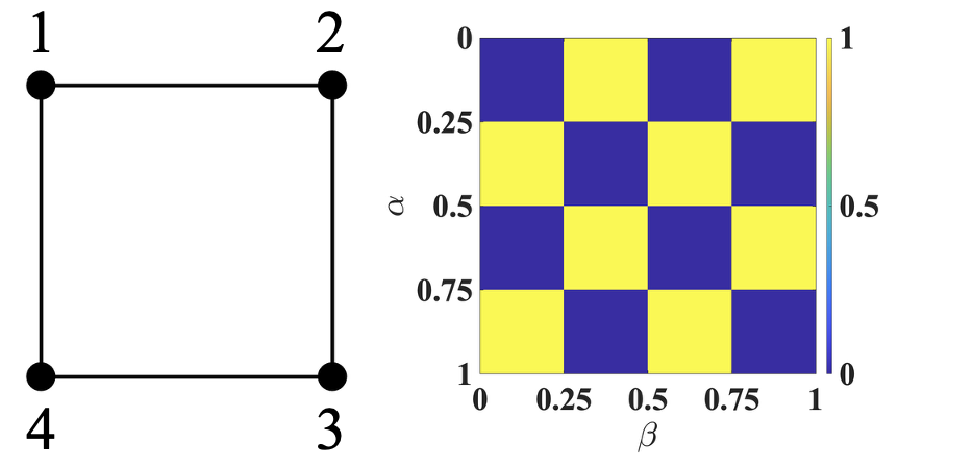}
	\includegraphics[width=0.493\linewidth]{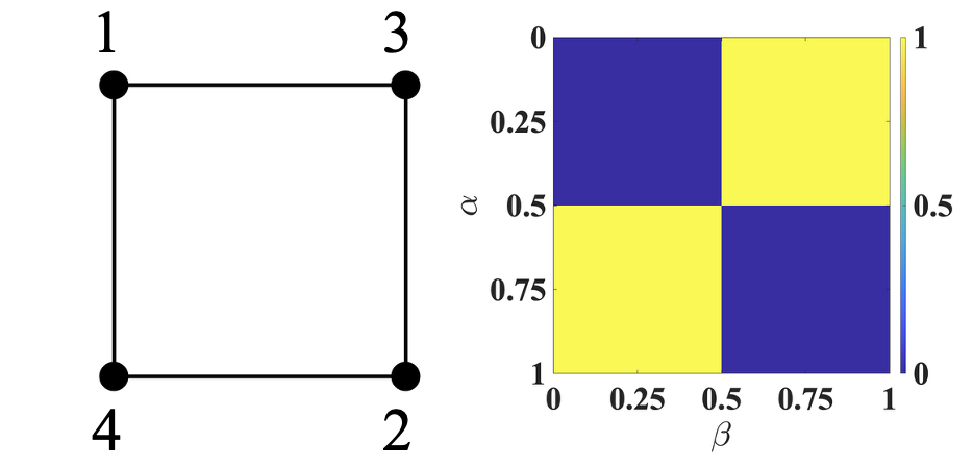}
	\caption{Two labeled graphs with the same network topology but different node labelings and their corresponding graphons.}
	\label{fig:graphon_cut}
\end{figure}

Graphons depend on the node labeling.
For example, the two labeled graphs shown in Figure~\ref{fig:graphon_cut} have the same network topology but different node labelings and induce different graphons.
Hence, directly comparing graphons does not capture the difference between the underlying network topologies.
To measure the structural difference independently of node labelings, we employ the {\em cut distance}.
The cut distance of two graphons $W_1$ and $W_2$ is defined by
\[
	\delta_\square(W_1, W_2) = \inf_{\psi \in \Psi} \left\| W_1 - W_2^\psi \right\|_{\square},
\]
where
$W_2^\psi(\alpha, \beta) = W_2(\psi(\alpha), \psi(\beta))$,
$\Psi$ denotes the set of all invertible measure preserving maps from $[0, 1]$ to $[0, 1]$,
and $\| \cdot \|_\square$ is called the {\em cut norm} and is defined by
\[
	\left\| W \right\|_{\square} = \sup_{Z_1, Z_2 \subset [0,1]} \left|\int_{Z_1 \times Z_2} W(\alpha, \beta) d\alpha d\beta\right|,
\]
where the supremum is taken over all measurable subsets $Z_i$.
The cut distance is a pseudometric, since different graphons can have distance zero, 
e.g., the graphons in Figure~\ref{fig:graphon_cut}.
By identifying graphons whose cut distance is zero, one obtains a metric space $(\tilde{\mathcal{W}_0}, \delta_\square)$, which is called the {\em graphon space}.
In this paper, we formulate an actuator placement problem on the graphon space and investigate the effect of perturbations of the underlying graphons on the controllability performance.


\subsection{Problem formulation and analysis}
This section reformulates Problem~\ref{prob:average} on the graphon space, and shows the obtained results. 
To this end, in this section we model the operators $A$, $P_0$, and $M$ appearing in the problem as operator-valued mappings on $\mathcal{W}_0$.
We introduce two classes $\mathscr{F}_1$ and $\mathscr{F}_2$ of mappings $F: \mathcal{W}_0 \to \mathcal{L}(L^2_{[0, 1]})$.
The class $\mathscr{F}_1$ (resp. $\mathscr{F}_2$) consists of all mappings $F$ satisfying the following conditions 1) and 2) (resp. 1) and 3)):
\begin{enumerate}
	\item 
	For any $W \in \mathcal{W}_0$ and any $\psi \in \Psi$, it holds that $F(W^\psi) = U_{\psi} F(W) {U_{\psi}}^{-1}$, 
	where $U_\psi$ is the operator on $L^2_{[0,1]}$ defined by $\left[ U_\psi f \right] (\alpha) = f(\psi(\alpha))$.

	\item 
	There exist constants $c \geq 0$ and $r > 0$, depending on $F$, such that 
	\begin{equation}\label{eq:cut_holder}
		\| F(W_1) - F(W_2) \|_{\mathrm{op}} \leq c \| W_1 - W_2 \|_{\square}^r
	\end{equation}
	for any $W_1, W_2 \in \mathcal{W}_0$.

	\item 
	$F(W) \in \mathcal{L}^1_{\geq 0}(L^2_{[0,1]})$ for any $W \in \mathcal{W}_0$, and
	there exist constants $c \geq 0$ and $r > 0$, depending on $F$, such that 
	\begin{equation}\label{eq:cut_holder_trace}
		\| F(W_1) - F(W_2) \|_{1} \leq c \| W_1 - W_2 \|_{\square}^r
	\end{equation}
	for any $W_1, W_2 \in \mathcal{W}_0$.
\end{enumerate}
The condition~1) ensures that the mapping is invariant under node relabelings. 
This is important to show that the problem is well-defined on the graphon space and depends only on the underlying graphon.
The conditions 2) and 3) describe how the associated operator varies under perturbations of the underlying graphon. 
These are important to show the H\"{o}lder continuity of the value function.
Note that $\mathscr{F}_2 \subset \mathscr{F}_1$, since $\| \cdot \|_{\mathrm{op}} \leq \| \cdot \|_1$.
In what follows, for any $F \in \mathscr{F}_1$ we denote by $F_W$ the operator in $\mathcal{L}(L^2_{[0, 1]})$ corresponding to $W \in \mathcal{W}_0$.
Examples of mappings in $\mathscr{F}_1$ and $\mathscr{F}_2$ are given in Remark~\ref{rmk:ex_ass}.

For the operator-valued mappings $A$, $P_0$, and $M$, we introduce the following assumptions:

\begin{assumption}\label{ass:A_label_invariant}
The operator-valued mapping $A: \mathcal{W}_0 \to \mathcal{L}(L^2_{[0, 1]})$ belongs to the class $\mathscr{F}_1$.
\end{assumption}

\begin{assumption}\label{ass:P0_label_invariant}
The operator-valued mapping $P_{0}: \mathcal{W}_0 \to \mathcal{L}(L^2_{[0, 1]})$ belongs to the class $\mathscr{F}_1$, and $P_{0,W} \in \mathcal{L}_{\mathrm{c}}(L^2_{[0, 1]})$ for any $W \in \mathcal{W}_0$.
\end{assumption}

\begin{assumption}\label{ass:m_label_invariant}
The operator-valued mapping $M: \mathcal{W}_0 \to \mathcal{L}^1_{\geq 0}(L^2_{[0, 1]})$ belongs to the class $\mathscr{F}_2$.
\end{assumption}

Under these assumptions, the actuator placement problem in this section is formulated as follows.

\begin{problem}\label{prob:label_free}
For a given $W \in \mathcal{W}_0$, 
find a function $S\in\mathcal{S}_0$ that maximizes $\mathrm{tr}[M_W Q_W(t_f)]$, where
\begin{align*}
	&Q_W(t_f) = e^{-A_W t_f} Q_{0, W} e^{-{A_W}' t_f} + G(W, S), \\
	&Q_{0, W} = {P_{0, W}}^{-1}, ~ G(W, S) = \int_{0}^{t_f} e^{-A_W \tau} B_S {B_S}' e^{-{A_W}' \tau} d\tau.
\end{align*}
\end{problem}

We denote by $J_{\mathrm{tr}}(W, S)$ the cost function to emphasize the dependence on $W$,
and by $V_{\mathrm{tr}}: \mathcal{W}_0 \to \mathbb{R}$ the value function of Problem~\ref{prob:label_free}, i.e., 
\[
	J_{\mathrm{tr}}(W, S) = \mathrm{tr} [M_W Q_W(t_f)], \quad 
	V_{\mathrm{tr}}(W) = \sup_{S \in \mathcal{S}_0} J_{\mathrm{tr}}(W, S).
\]
As the main result of this section, we show that $V_{\mathrm{tr}}$ is H\"{o}lder continuous with respect to the cut distance $\delta_\square$.

\begin{rmk}\label{rmk:ex_ass}
Examples of $A$, $P_{0}$ and $M$ that satisfy Assumptions~\ref{ass:A_label_invariant}, \ref{ass:P0_label_invariant}, and \ref{ass:m_label_invariant} include the following mappings.
\begin{itemize}
	\item Let $A_W = T_W$, where $T_W$ is defined by~\eqref{eq:T_W_def}.
	From~\cite[Lemma E.6]{Jan13} and \cite[Lemma 8.11]{lov12}, we have
	\begin{align*}
		\| A_{W_1} - A_{W_2} \|_{\mathrm{op}} 
		\leq 2 \sqrt{2} \| W_1 - W_2 \|_{\square}^{1/2}
	\end{align*}
	for any $W_1, W_2 \in \mathcal{W}_0$.
	Furthermore, we have 
	\begin{equation}\label{eq:unitary_TW}
	\begin{aligned}
	\begin{split}
		\left[T_{W^\psi} f \right] (\alpha)
		&= \int_{0}^{1} W(\psi(\alpha), \psi(\beta)) f(\beta) d\beta\\
		&= \int_{0}^{1} W(\psi(\alpha), \beta) \left[ U_{\psi^{-1}} f \right](\beta) d\beta\\
		&= \left[T_{W} {U_\psi}^{-1} f \right] (\psi(\alpha))\\
		&= \left[U_\psi T_{W} {U_\psi}^{-1} f \right] (\alpha)
	\end{split}
	\end{aligned}
	\end{equation}
	for any $\psi \in \Psi$, where 
	the second equality follows from the property of invertible measure preserving maps~\cite[Appendix A.3.2]{lov12},
	and the third equality follows from the statement~1) of Lemma~\ref{lem:label_free} below.
	Thus, we have
	\begin{align*}
		A_{W^\psi} 
		= T_{W^\psi} 
		= U_\psi T_{W} {U_{\psi}}^{-1}
		= U_\psi A_{W} {U_{\psi}}^{-1},
	\end{align*}
	and $A$ belongs to the class $\mathscr{F}_1$.

	\item Let $P_{0, W} = \delta_1 I + \delta_2 T_W^2$ with $\delta_1>0$ and $\delta_2 \geq 0$.
	This operator imposes larger penalties on the final state along the eigenvectors of $T_W$ corresponding to eigenvalues of larger magnitudes.
	Note that $P_{0, W}$ is coercive, since
	$(P_{0, W} f, f) = \delta_1 \| f \|_2^2 + \delta_2 \| T_W f \|_2^2 \geq \delta_1 \| f \|_2^2$
	for any $f \in L^2_{[0, 1]}$.
	Note also that
	$T_{W^\psi}^2
	= ( U_\psi T_{W} {U_{\psi}}^{-1} )^2
	= U_\psi T_{W}^2 {U_{\psi}}^{-1}$
	for any $\psi \in \Psi$ from~\eqref{eq:unitary_TW}.
	This gives $P_{0, W^\psi} =  U_\psi P_{0, W} {U_{\psi}}^{-1}$.
	Note also that
	\begin{equation}\label{eq:continuity_TW2}
	\begin{aligned}
	\begin{split}
		&\| T_{W_1}^2 - T_{W_2}^2 \|_{\mathrm{op}} \\
		&= \left\| T_{W_1} (T_{W_1} - T_{W_2}) + (T_{W_1} - T_{W_2})T_{W_2} \right\|_{\mathrm{op}}\\
		&\leq \left( \left\| T_{W_1} \right\|_{\mathrm{op}} + \left\| T_{W_2} \right\|_{\mathrm{op}} \right) \left\| T_{W_1} - T_{W_2} \right\|_{\mathrm{op}} \\
		&\leq 4 \sqrt{2} \| W_1 - W_2 \|_{\square}^{1/2}
	\end{split}
	\end{aligned}
	\end{equation}
	for any $W_1, W_2 \in \mathcal{W}_0$.
	Hence, $\| P_{0, W_1} - P_{0, W_2} \|_{\mathrm{op}} \leq 4 \sqrt{2} \delta_2 \| W_1 - W_2 \|_{\square}^{1/2}$.
	Thus, $P_{0}$ belongs to the class $\mathscr{F}_1$.

	\item Let $M_W = m_W^2$, where $m\in\mathscr{F}_1$, $m_W={m_W}'$ for all $W \in \mathcal{W}_0$, and $\sup_{W \in \mathcal{W}_0} \| m_W \|_1 < \infty$; for example, $m_W = T_W^2$ satisfies these conditions.
	Note that $M_W \in \mathcal{L}^1_{\geq 0}(L^2_{[0, 1]})$, since
	$(M_W f, f) = \| m_W f \|_2^2 \geq 0$ for all $f \in L^2_{[0,1]}$ and
	\begin{align*}
		\| M_W \|_1 
		\leq \sup_{W \in \mathcal{W}_0} \| m_W \|_1 \sup_{W \in \mathcal{W}_0} \| m_W \|_{\mathrm{op}} 
		< \infty,
	\end{align*}
	where the last relation follows from the statement~6) in Lemma~\ref{lem:label_free} below.
	Note also that $M_{W^\psi} =  U_\psi M_{W} {U_{\psi}}^{-1}$ for any $\psi \in \Psi$.
	Note also that
	\[
		\| M_{W_1} - M_{W_2} \|_1 
		\leq 2 c \sup_{W \in \mathcal{W}_0} \| m_W \|_1 \| W_1 - W_2 \|_{\square}^r
	\]
	for any $W_1, W_2 \in \mathcal{W}_0$,
	where $c$ and $r$ are the constants in~\eqref{eq:cut_holder} for $m$.
	Thus, $M$ belongs to the class $\mathscr{F}_2$.
	

	%
	\item More generally, perturbation theory for functions of operators is useful to design operators that belong to the class $\mathscr{F}_1$. 
	In~\cite[Theorem 1.7.2]{AlePel16}, it is shown that a function $g: \mathbb{R} \to \mathbb{R}$ belongs to the class $\Lambda_r(\mathbb{R})$ of H\"{o}lder functions of order $r \in (0, 1)$ (i.e., there exists a constant $c \geq 0$ such that $|g(a) - g(b)| \leq c |a - b|^r$ for all $a, b \in \mathbb{R}$) if and only if it is operator H\"{o}lder of order $r$ (i.e., there exists a constant $c \geq 0$ such that $\| g(D_1) - g(D_2) \|_{\mathrm{op}} \leq c \| D_1 - D_2 \|_{\mathrm{op}}^r$ for any self-adjoint operators $D_1, D_2 \in \mathcal{L}(L^2_{[0, 1]})$), where $g(D_i)$ is the function of operator $D_i$.
	Hence, for the spectral representation $T_W = \sum_{i=1}^{\infty} \sigma_i(T_W) \Pi_i$, where $\{\sigma_i(T_W)\}$ are the eigenvalues of $T_W$ and $\Pi_i$ is the orthogonal projection onto the eigenspace corresponding to $\sigma_i(T_W)$,
	by taking a function $g \in \Lambda_r(\mathbb{R})$,
	we obtain an operator $g(T_W) = \sum_{i=1}^{\infty} g(\sigma_i(T_W)) \Pi_i$ that satisfies $\| g(T_{W_1}) - g(T_{W_2}) \|_{\mathrm{op}} \leq c \| W_1 - W_2 \|_{\square}^{r/2} $ for any $W_1, W_2 \in \mathcal{W}_0$, where $c \geq 0$ is a constant.
	In addition, for any $\psi \in \Psi$, the set of eigenvalues of $T_{W^\psi}$ is equal to that of $T_W$, and the orthogonal projection onto the eigenspace corresponding to $\sigma_i(T_{W^\psi})$ is given by $U_\psi \Pi_i {U_\psi}^{-1}$.
	Hence, we have $g(T_{W^\psi}) = U_\psi g(T_{W}) {U_\psi}^{-1}$.
	Thus, $g(T_{(\cdot)}) \in \mathscr{F}_1$. 
	Furthermore, it is also shown that if a function $g$ belongs to the Besov space $B_{\infty, 1}^{1}(\mathbb{R})$, then it is operator Lipschitz; see~\cite[Theorem 1.6.1]{AlePel16}. 
\end{itemize}
\end{rmk}

The following lemma summarizes the basic properties of measure preserving maps $\psi \in \Psi$ and the classes $\mathscr{F}_1$ and $\mathscr{F}_2$.

\begin{lemma}\label{lem:label_free}
The following hold.
\begin{enumerate}
	\item For any $\psi \in \Psi$, we have $U_{\psi^{-1}} = {U_{\psi}}^{-1} = {U_{\psi}}'$, and $U_\psi$ is a unitary operator. 
	In addition, we have $\| {U_\psi} D U_{\psi^{-1}} \|_{\mathrm{op}} = \| D \|_{\mathrm{op}} $ for any $D \in \mathcal{L}(L^2_{[0,1]})$.
	\item For any $S \in \mathcal{S}_0$ and $\psi \in \Psi$, we have $B_{S^\psi} = {U_\psi} B_{S} {U_\psi}^{-1}$, where $S^{\psi} = U_\psi S$.
	\item Suppose Assumption~\ref{ass:A_label_invariant} holds. 
	Then, for any $W \in \mathcal{W}_0$, $S \in \mathcal{S}_0$, and $\psi \in \Psi$, we have $G(W^\psi, S^\psi) = {U_\psi} G(W, S) {U_\psi}^{-1}$.
	\item Suppose Assumption~\ref{ass:P0_label_invariant} holds. 
	Then, for any $W \in \mathcal{W}_0$ and $\psi \in \Psi$, we have $Q_{0, W^\psi} = U_{\psi} Q_{0, W} {U_{\psi}}^{-1}$.
	\item Suppose Assumptions~\ref{ass:A_label_invariant}, \ref{ass:P0_label_invariant}, and \ref{ass:m_label_invariant} hold. 
	Then, for any $W \in \mathcal{W}_0$ and $\psi \in \Psi$, we have
	\[
		V_{\mathrm{tr}} (W) 
		= \sup_{S \in \mathcal{S}_0} J_{\mathrm{tr}}(W^\psi, S^\psi)
		= V_{\mathrm{tr}} (W^\psi). 
	\]
	\item Suppose Assumption~\ref{ass:A_label_invariant} holds. Then, we have $\sup_{W \in \mathcal{W}_0} \| A_{W} \|_{\mathrm{op}} < \infty$.
	\item Suppose Assumption~\ref{ass:P0_label_invariant} holds. Then, there exists $\kappa>0$ such that $(P_{0,W} f, f) \geq \kappa \| f \|_{2}^2$ for any $f \in L^2_{[0,1]}$ and $W \in \mathcal{W}_0$. We also have $\sup_{W \in \mathcal{W}_0} \| Q_{0,W} \|_{\mathrm{op}} \leq \kappa^{-1}$.
	\item Suppose Assumption~\ref{ass:m_label_invariant} holds. Then, we have $\sup_{W \in \mathcal{W}_0} \| M_{W} \|_{1} < \infty$.
\end{enumerate}
\end{lemma}

\begin{IEEEproof}
See Appendix~\ref{sec:app_label_free}.
\end{IEEEproof}

We now present the main result of this section.
The result also implies that the optimal values are the same for equivalent graphons 
(i.e., if $\delta_\square(W_1, W_2) = 0$, then $V_{\mathrm{tr}}(W_1) = V_{\mathrm{tr}}(W_2)$).
In other words, Problem~\ref{prob:label_free} is well-defined on the space $(\tilde{\mathcal{W}_0}, \delta_\square)$.

\begin{theorem}\label{thm:continuity_V}
Suppose Assumptions~\ref{ass:A_label_invariant}, \ref{ass:P0_label_invariant}, and \ref{ass:m_label_invariant} hold.
For $A$, $P_0$, and $M$, we denote the constants in~\eqref{eq:cut_holder} and~\eqref{eq:cut_holder_trace} by $c_A, c_P, c_M \geq 0$ and $r_A, r_P, r_M >0$, respectively.
Put
\begin{align*}
	&\overline{A} = \sup_{W \in \mathcal{W}_0} \| A_W \|_{\mathrm{op}}, \quad
		\overline{Q} = \sup_{W \in \mathcal{W}_0} \| Q_{0, W} \|_{\mathrm{op}}, \\
	&\overline{M} = \sup_{W \in \mathcal{W}_0} \| M_W \|_{1}, \quad
		c_1 = 2 t_f \overline{M} e^{2\overline{A} t_f} \overline{Q}, \\
	&c_2 = \overline{M} e^{2\overline{A} t_f} \overline{Q}^2, \quad
		c_3 = e^{2\overline{A} t_f} \overline{Q}, \quad
		c_4 = t_f^2 \overline{M} e^{2\overline{A} t_f}, \\
	&c_5 = t_f e^{2 \overline{A} t_f},\quad
		c = (c_1 + c_4) c_A e^{c_A t_f} + c_2 c_P + (c_3 + c_5) c_M,\\
	&r = \min \left\{ r_A, r_P, r_M \right\}.	
\end{align*}
For any $W_1, W_2 \in \mathcal{W}_0$, we have
\begin{align*}
	| V_{\mathrm{tr}}(W_1) - V_{\mathrm{tr}}(W_2) | \leq c \delta_\square(W_1, W_2)^r.
\end{align*}
\end{theorem}

\begin{IEEEproof}
Define 
\begin{align*}
	&J_{\mathrm{tr}}^{(1)}(W) = \mathrm{tr} [M_W e^{-A_W t_f} Q_{0, W} e^{-{A_W}' t_f}],\\
	&J_{\mathrm{tr}}^{(2)}(W, S) = \mathrm{tr} [M_W G(W, S)],
\end{align*}
where $W \in \mathcal{W}_0$ and $S \in \mathcal{S}_0$.
Take any $W_1, W_2 \in \mathcal{W}_0$ and $\psi \in \Psi$.
From Lemma~\ref{lem:label_free}, we have $V_{\mathrm{tr}}(W_i) = V_{\mathrm{tr}}(W_i^\psi)$ for any $i \in \left\llbracket 2 \right\rrbracket$.
Hence,
\begin{equation}\label{eq:error_V}
\begin{aligned}
\begin{split}
	| V_{\mathrm{tr}}(W_1) - V_{\mathrm{tr}}(W_2) | 
	&\leq \left| J_{\mathrm{tr}}^{(1)} (W_1) - J_{\mathrm{tr}}^{(1)} (W_2^\psi) \right| 
		+ \left| \sup_{S \in \mathcal{S}_0} J_{\mathrm{tr}}^{(2)}(W_1, S) - \sup_{S \in \mathcal{S}_0} J_{\mathrm{tr}}^{(2)}(W_2^\psi, S) \right|\\
	&\leq \left| J_{\mathrm{tr}}^{(1)} (W_1) - J_{\mathrm{tr}}^{(1)} (W_2^\psi) \right| 
		+ \sup_{S \in \mathcal{S}_0} \left| J_{\mathrm{tr}}^{(2)}(W_1, S) - J_{\mathrm{tr}}^{(2)}(W_2^\psi, S) \right|.
\end{split}
\end{aligned}
\end{equation}

For the first term in the right-hand side of~\eqref{eq:error_V}, an upper bound is derived as follows.
Put 
$A_k = A_{W_k}$, $P_{0, k} = P_{0, W_k}$, $Q_{0, k} = Q_{0, W_k}$, $M_k = M_{W_k}$ for $k \in \{1, 2\}$,
$A_2^\psi = A_{W_2^\psi}$, $P_{0, 2}^\psi = P_{0, W_2^\psi}$, $Q_{0, 2}^\psi = Q_{0, W_2^\psi}$, and $M_2^\psi = M_{W_2^\psi}$.
We have
\begin{align*}
	\left| J_{\mathrm{tr}}^{(1)} (W_1) - J_{\mathrm{tr}}^{(1)} (W_2^\psi) \right| 
	& \leq \left| \mathrm{tr} \left[ M_1 (e^{-A_1 t_f} Q_{0, 1} e^{-{A_1}' t_f} - e^{-A_1 t_f} Q_{0, 1} e^{-{A_2^\psi}' t_f})\right] \right| \\
	& \mspace{20mu}+ \left| \mathrm{tr} \left[ M_1 (e^{-A_1 t_f} Q_{0, 1} e^{-{A_2^\psi}' t_f} - e^{-A_1 t_f} Q_{0, 2}^\psi e^{-{A_2^\psi}' t_f})\right] \right| \\
	& \mspace{20mu}+ \left| \mathrm{tr} \left[ M_1 (e^{-A_1 t_f} Q_{0, 2}^\psi e^{-{A_2^\psi}' t_f} - e^{-A_2^\psi t_f} Q_{0, 2}^\psi e^{-{A_2^\psi}' t_f})\right] \right| \\
	& \mspace{20mu}+ \left| \mathrm{tr} \left[ (M_1 - M_2^\psi) e^{-A_2^\psi t_f} Q_{0, 2}^\psi e^{-{A_2^\psi}' t_f}\right] \right| \\
	%
	%
	& \leq \left\| M_1 \right\|_1 e^{\left \| A_1\right\|_{\mathrm{op}} t_f} \left\| Q_{0, 1} \right\|_{\mathrm{op}} \left\| e^{-{A_1}' t_f} - e^{-{A_2^\psi}' t_f} \right\|_{\mathrm{op}} \\
	& \mspace{20mu}+ \left\| M_1 \right\|_1 e^{\left\| A_1\right\|_{\mathrm{op}} t_f} \left\| Q_{0, 1} - Q_{0, 2}^\psi \right\|_{\mathrm{op}} 
	e^{\left\|{A_2^\psi}' \right\|_{\mathrm{op}} t_f} \\
	& \mspace{20mu}+ \left\| M_1 \right\|_1 \left\| e^{-A_1 t_f} - e^{-A_2^\psi t_f} \right\|_{\mathrm{op}} \left\| Q_{0, 2}^\psi \right\|_{\mathrm{op}} e^{\left\| {A_2^\psi}' \right\|_{\mathrm{op}} t_f} \\
	& \mspace{20mu}+ \left\| M_1 - M_2^\psi \right\|_1 e^{\left\| A_2^\psi \right\|_{\mathrm{op}} t_f} \left\| Q_{0, 2}^\psi \right\|_{\mathrm{op}} e^{\left\|{A_2^\psi}' \right\|_{\mathrm{op}} t_f}.
\end{align*}
Note that we have
$\|{A_2^\psi}' \|_{\mathrm{op}} = \| A_2^\psi \|_{\mathrm{op}}$
from~\cite[Lemma A.3.63]{CurZwa20},
and 
$\| A_2^\psi \|_{\mathrm{op}} = \| A_2 \|_{\mathrm{op}}$ and 
$\| Q_{0, 2}^\psi \|_{\mathrm{op}} = \| Q_{0, 2} \|_{\mathrm{op}}$
from the statement~1) in Lemma~\ref{lem:label_free}.
Note also that 
\begin{equation}\label{eq:error_A1_A2}
\begin{aligned}
\begin{split}
	\left\| e^{-{A_1}' t_f} - e^{-{A_2^\psi}' t_f} \right\|_{\mathrm{op}}
	&=  \left\| e^{-A_1 t_f} - e^{-A_2^\psi t_f} \right\|_{\mathrm{op}} \\
	&\leq e^{\left\| A_1 \right\|_{\mathrm{op}} t_f} \left( e^{\left\| A_1 - A_2^\psi \right\|_{\mathrm{op}} t_f} - 1\right)\\
	&\leq e^{\left\| A_1 \right\|_{\mathrm{op}} t_f} \left\| A_1 - A_2^\psi \right\|_{\mathrm{op}} t_f e^{\left\| A_1 - A_2^\psi \right\|_{\mathrm{op}} t_f},
\end{split}
\end{aligned}
\end{equation}
where the first and second relations follow from~\cite[Corollary 10.6, p.~41 and~Corollary 1.3, p.~78]{Paz12}, respectively. 
From 
\begin{align*}
	\left\| Q_{0, 1} - Q_{0, 2}^\psi \right\|_{\mathrm{op}} 
	= \left\| Q_{0, 2}^\psi ( P_{0, 2}^\psi - P_{0, 1} ) Q_{0, 1} \right\|_{\mathrm{op}} 
	\leq \left\| Q_{0, 2} \right\|_{\mathrm{op}} \left\| P_{0, 2}^\psi - P_{0, 1} \right\|_{\mathrm{op}} \left\| Q_{0, 1} \right\|_{\mathrm{op}},
\end{align*}
we have 	
\begin{equation}\label{eq:error_J1}
\begin{aligned}
\begin{split}
	\left| J_{\mathrm{tr}}^{(1)} (W_1) - J_{\mathrm{tr}}^{(1)} (W_2^\psi) \right| 
	\leq c_1 \left\| A_1 - A_2^\psi \right\|_{\mathrm{op}} e^{\left\| A_1 - A_2^\psi \right\|_{\mathrm{op}} t_f}
		+ c_2 \left\| P_{0, 1} - P_{0, 2}^\psi \right\|_{\mathrm{op}} 
		+ c_3 \left\| M_1 - M_2^\psi \right\|_{1}.
\end{split}
\end{aligned}
\end{equation}

We next derive an upper bound for the second term in the right-hand side of~\eqref{eq:error_V}.
For any $S \in \mathcal{S}_0$, we have
\begin{align*}
	 \left| J_{\mathrm{tr}}^{(2)} (W_1, S) - J_{\mathrm{tr}}^{(2)} (W_2^\psi, S) \right| 
	%
	%
	\leq \left\| M_1 \right\|_1 \left\| G(W_1, S) - G(W_2^\psi, S) \right\|_{\mathrm{op}} 
	+ \left\| M_1 - M_2^\psi \right\|_1 \left\|G(W_2^\psi, S) \right\|_{\mathrm{op}}.
\end{align*}
Note that
\begin{align*}
	\left\| G(W_1, S) - G(W_2^\psi, S) \right\|_{\mathrm{op}} 
	& \leq \int_{0}^{t_f} \left\| e^{-A_1 \tau} B_S e^{-{A_1}' \tau} - e^{-A_1 \tau} B_S e^{-{A_2^\psi}' \tau} \right\|_{\mathrm{op}} d\tau \\
	& \mspace{20mu}+ \int_{0}^{t_f} \left\| e^{-A_1 \tau} B_S e^{-{A_2^\psi}' \tau} - e^{-A_2^\psi \tau} B_S e^{-{A_2^\psi}' \tau} \right\|_{\mathrm{op}} d\tau \\
	& \leq \frac{t_f^2}{2} \left(e^{2\left\|A_1\right\|_{\mathrm{op}} t_f}+e^{2\left\| A_2 \right\|_{\mathrm{op}} t_f}\right) \left\| A_1 - A_2^\psi \right\|_{\mathrm{op}} e^{\left\| A_1 - A_2^\psi \right\|_{\mathrm{op}} t_f}.
\end{align*}
where the last inequality follows from~\cite{Paz12}, as in~\eqref{eq:error_A1_A2}. 
From
$\|G(W_2^\psi, S) \|_{\mathrm{op}}\leq t_f e^{2\| A_2 \|_{\mathrm{op}} t_f}$,
for any $S \in \mathcal{S}_0$ we have
\begin{equation}\label{eq:error_J2}
\begin{aligned}
\begin{split}
	\left| J_{\mathrm{tr}}^{(2)} (W_1, S) - J_{\mathrm{tr}}^{(2)} (W_2^\psi, S) \right| 
	\leq c_4 \left\| A_1 - A_2^\psi \right\|_{\mathrm{op}} e^{\left\| A_1 - A_2^\psi \right\|_{\mathrm{op}} t_f} + c_5 \left\| M_1 - M_2^\psi \right\|_{1}.
\end{split}
\end{aligned}
\end{equation}

It follows from~\eqref{eq:error_V}, \eqref{eq:error_J1}, \eqref{eq:error_J2}, 
Assumptions~\ref{ass:A_label_invariant}, \ref{ass:P0_label_invariant}, 
and~\ref{ass:m_label_invariant}, and $\| W_1 - W_2^\psi \|_{\square} \leq 1$ 
that we have
\begin{align*}
	| V_{\mathrm{tr}}(W_1) - V_{\mathrm{tr}}(W_2) | 
	&\leq (c_1 + c_4) c_A \left\| W_1 - W_2^\psi \right\|_{\square}^{r_A} e^{c_A \left\| W_1 - W_2^\psi \right\|_{\square}^{r_A} t_f} 
	+ c_2 c_P \left\| W_{1} - W_{2}^\psi \right\|_{\square}^{r_P} + (c_3 + c_5) c_M \left\| W_1 - W_2^\psi \right\|_{\square}^{r_M} \\
	&\leq c \left\| W_{1} - W_{2}^\psi \right\|_{\square}^{r}.
\end{align*}
Since this holds for any $\psi \in \Psi$, the result follows.
\end{IEEEproof}

\begin{rmk}\label{rmk:section3_not_invariant}
Let us consider Problem~\ref{prob:main_limit} with the parameters
\begin{align*}
	&A = T_W, \quad W(\alpha, \beta) = 0.5 + 0.1 \sum_{i=1}^{3} \phi_i(\alpha) \phi_i(\beta),\\
	&\phi_1(\alpha) = \sqrt{2} \sin(2 \pi \alpha), \quad 
		\phi_2(\alpha) = \sqrt{2} \sin(6 \pi \alpha),\quad
		\phi_3(\alpha) = -\mathbbm{1}_{[0, 0.25)} + \mathbbm{1}_{[0.25, 0.75)} -\mathbbm{1}_{[0.75, 1]},
\end{align*}
$P_0 = I$, $t_f = 5$, and $p = 0.2$.
Note that the set of eigenvalues of $A$ is given by $\{ 0.1, 0.5, 0 \}$, where the eigenvalue $0.1$ is with multiplicity~$3$.
The functions $\{ \phi_i \}_{i=1}^{3}$ form an orthonormal basis of the eigenspace corresponding to the eigenvalue $0.1$,
and $\mathbbm{1}_{[0,1]}$ is a normalized eigenvector corresponding to the eigenvalue $0.5$.
We index the eigenvalues as $\lambda_i = 0.1$ for $i \in \left\llbracket 3 \right\rrbracket$, $\lambda_4 = 0.5$, and $\lambda_i = 0$ for $i \geq 5$,
and take weights by
$\theta_i= 1 / 3$ for $i \in \left\llbracket 3 \right\rrbracket$ and $\theta_i = 0$ for $i \geq 4$,
so that only the eigenspace corresponding to the eigenvalue $0.1$ contributes to the cost function.
For these parameters, the optimal value of Problem~\ref{prob:main_limit} is computed as $1.137035$.
Next, we replace the orthonormal basis $\{\phi_i\}_{i=1}^{3}$ by another orthonormal basis $\{\tilde{\phi}_i\}_{i=1}^{3}$ via an orthogonal transformation, while keeping all other problem data unchanged.
For this formulation, the optimal value is computed as $1.115266$.
Thus, although the underlying graphon remains unchanged, the optimal value changes according to the choice of eigenvectors.
This numerically illustrates that Problem~\ref{prob:main_limit} 
is not well-defined on the graphon space.
\end{rmk}

As a consequence of Theorem~\ref{thm:continuity_V}, it follows that
if two graphons are close in the cut norm after a relabeling, then an optimal solution for one graphon yields an approximately optimal solution for the other after applying the same relabeling.

\begin{corollary}
Suppose Assumptions~\ref{ass:A_label_invariant}, \ref{ass:P0_label_invariant}, and \ref{ass:m_label_invariant} hold.
For given $W_1, W_2 \in \mathcal{W}_0$, 
let $S_i^\star \in \argmax_{S\in \mathcal{S}_0} J_{\mathrm{tr}}(W_i, S)$, where $i \in \left\llbracket 2 \right\rrbracket$.
If $\| W_1 - W_2^\psi \|_\square \leq \varepsilon$ for some $\varepsilon>0$ and $\psi \in \Psi$,
then we have
\[
	\left| V_{\mathrm{tr}}(W_1) - J_{\mathrm{tr}}(W_1, S_2^\psi) \right| \leq 2 c \varepsilon^r.
\]
where $c \geq 0$ and $r>0$ are defined in Theorem~\ref{thm:continuity_V}.
\end{corollary}

\begin{IEEEproof}
Note that $S_1^\star$ and $S_2^\star$ can be taken by Theorem~\ref{thm:existence_label_invariant}.
We have 
$V_{\mathrm{tr}}(W_2) = J_{\mathrm{tr}}(W_2^\psi, S_2^\psi)$ by~\eqref{eq:equivalence_relabeling} in Appendix~\ref{sec:app_label_free}.
We also have
\begin{equation}\label{eq:error_relabeling}
\begin{aligned}
\begin{split}
	\left| J_{\mathrm{tr}}(W_2^\psi, S_2^\psi) - J_{\mathrm{tr}}(W_1, S_2^\psi) \right|
	&\leq \sup_{S \in \mathcal{S}_0} \left| J_{\mathrm{tr}}(W_2^\psi, S^\psi) - J_{\mathrm{tr}}(W_1, S^\psi) \right| \\
	&= \sup_{S \in \mathcal{S}_0} \left| J_{\mathrm{tr}}(W_2^\psi, S) - J_{\mathrm{tr}}(W_1, S) \right|,
\end{split}
\end{aligned}
\end{equation}
where
the second relation can be verified by an argument similar to that used for the statement 5) in Lemma~\ref{lem:label_free}.
The right-hand side of~\eqref{eq:error_relabeling} is bounded above by that of~\eqref{eq:error_V},
which is further bounded above by $c \| W_2^\psi - W_1\|_{\square}^r$ as seen in the proof of Theorem~\ref{thm:continuity_V}.
It follows from Theorem~\ref{thm:continuity_V} that
\begin{align*}
	\left| V_{\mathrm{tr}}(W_1) - J_{\mathrm{tr}}(W_1, S_2^\psi) \right| 
	&\leq \left| V_{\mathrm{tr}}(W_1) -  V_{\mathrm{tr}}(W_2) \right| + \left| V_{\mathrm{tr}}(W_2) - J_{\mathrm{tr}}(W_1, S_2^\psi) \right|\\
	&\leq c \delta_\square(W_1, W_2)^r + c \left\| W_2^\psi - W_1\right\|_{\square}^r.
\end{align*}
Since $\delta_\square(W_1, W_2) \leq \| W_2^\psi - W_1\|_{\square}$, the result follows.
\end{IEEEproof}

\section{Example}\label{sec:example}

\begin{figure}[t]
	\centering
	\includegraphics[width=0.7\linewidth]{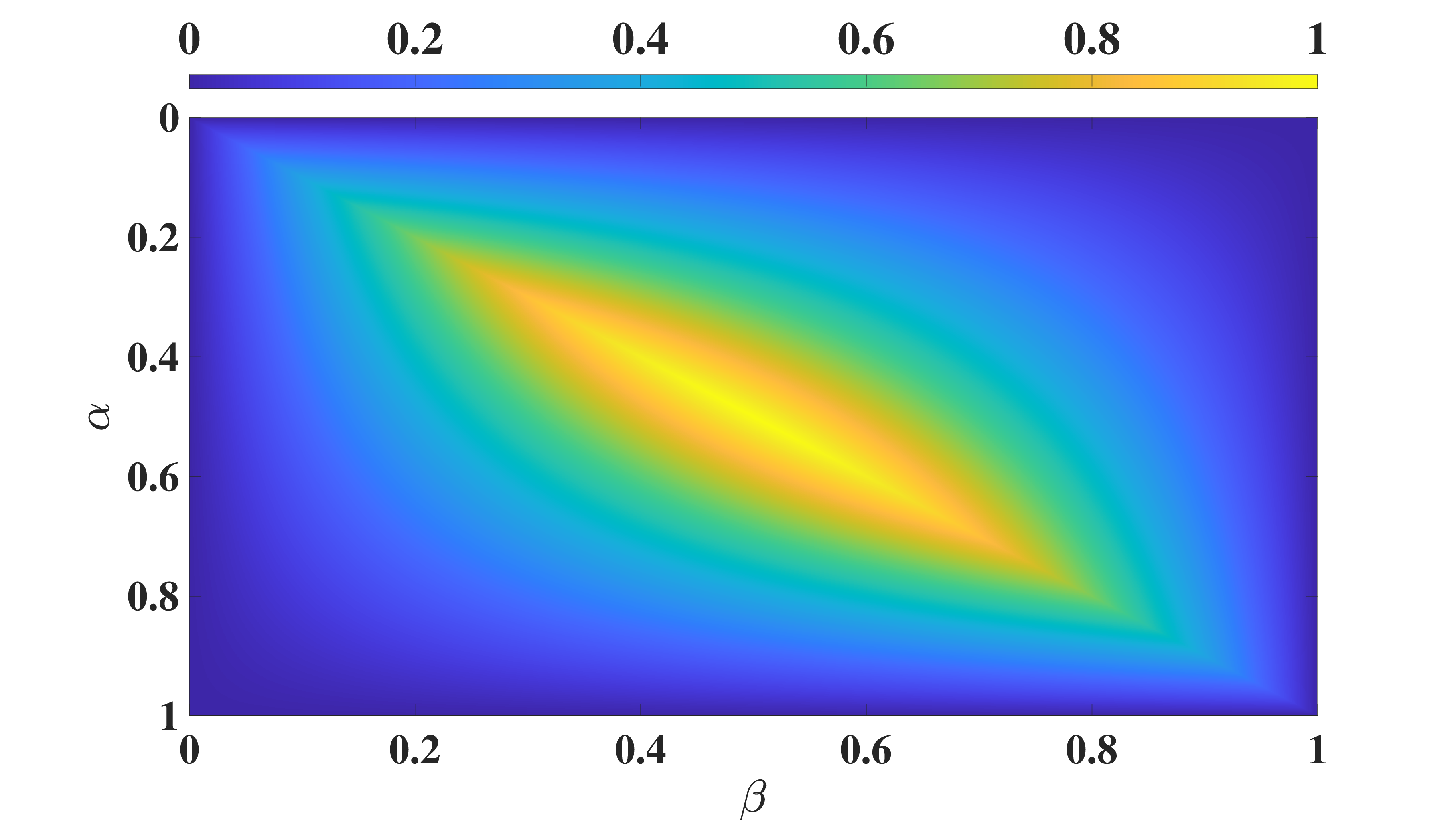}
	\caption{The graphon $W$ defined by~\eqref{eq:graphon}.}
	\label{fig:graphon}
\end{figure} 

This section illustrates the proposed method through numerical simulations. 
We consider the following infinite-dimensional Susceptible--Infected--Susceptible (SIS) model: 
\begin{equation}\label{eq:nonlinear_sis}
    \dot{x}(t) = -c_R x(t) + c_I (\mathbbm{1}_{[0,1]} - x(t)) T_W x(t) + B_S u(t),
\end{equation}
where 
$x(t)$ denotes the probability that the individual indexed by $\alpha \in [0,1]$ is infected at time $t$;
$u(t)$ denotes external interventions such as vaccination or medication at time $t$; 
$B_S$ maps control actions to the corresponding subpopulation;
$T_W$ is the operator defined by~\eqref{eq:T_W_def};
$c_R > 0$ is the recovery rate;
and $c_I > 0$ is the infection rate~\cite{DelDroZit22}.
Following the study~\cite{CroStr23} for COVID-19, we set $c_R = 1/14$ and $c_I = 0.2$.
When the state $x(t)$ is close to zero (e.g., in the early stage of an epidemic), $\mathbbm{1}_{[0,1]} - x(t)$ is close to $\mathbbm{1}_{[0,1]}$. 
Under this approximation, the model \eqref{eq:nonlinear_sis} can be linearized as the system~\eqref{eq:system} with $A= -c_R I + c_I T_W$.

In this simulation, we employ the graphon
\begin{equation}\label{eq:graphon}
	W(\alpha, \beta) = w \sinh(\min\{\alpha, \beta\}) \sinh(1-\max\{\alpha, \beta\}),
\end{equation}
where $w > 0$ is chosen so that $\max_{(\alpha, \beta)\in[0,1]^2} W(\alpha, \beta) = 1$.
Figure~\ref{fig:graphon} shows the graphon $W$.
This graphon represents a spatially heterogeneous interaction structure
with stronger interactions near the center of the domain and weaker interactions toward the boundaries. 
The operator $T_W$ is compact and self-adjoint~\cite[Theorem A.3.25 and Example A.3.62]{CurZwa20}.
Hence, it has eigenvectors $\{\phi_i\}$ that form an orthonormal basis of $L^2_{[0,1]}$~\cite[Theorem 2.3]{Kna05}.
More precisely, following the method in~\cite[Chapter 2]{GhaSpa03}, the eigenvalues and the corresponding eigenvectors are given by 
$\zeta_i = w (1 + i^2 \pi^2 )^{-1} \sinh(1)$ and $\phi_i(\alpha) = \sqrt{2} \sin(i \pi \alpha)$,
where $i \in \mathbb{N}$.
Note that the eigenvectors of $T_W$ are also those of $A$, and the corresponding eigenvalues of $A$ are given by $\lambda_i = -c_R + c_I \zeta_i$.
Hence, $A$ is diagonalizable.

\subsection{Example 1}\label{subsec:ex1}
We consider the first formulation.
We set the weights $\{\theta_i\}$ as follows. 
Since the constants $a_1$ and $r_1$ are smaller than those for $i \geq 2$ due to $\lambda_1 > 0$ and $\lambda_i < 0$ for $i \geq 2$, 
$d_1$ tends to take a relatively small value. 
As shown in the proof of Proposition~\ref{prop:geo}, for any initial state $x_0 = \sum_{i=1}^{\infty} q_i \phi_i \in \mathcal{R}_1$, it holds that $q_i \leq d_i$ for all $i$. 
Therefore, if some $d_i$ are extremely small, the set $\mathcal{R}_1$ becomes severely restricted. 
In view of this, we employ the following non-increasing and piecewise constant sequence:
$\theta_{1} = 1/11$ 
and $\theta_{1+10k+j} = 0.5^{k+1} \theta_1$ for $j \in \left\llbracket 10 \right\rrbracket$ and $k \in \mathbb{N}\cup\{0\}$. 
Note that we can confirm that the assumptions in Proposition~\ref{prop:convex-feasible-example} are satisfied.
Hence, from Theorem~\ref{thm:equivalence}, an optimal solution to Problem~\ref{prob:main_finite} can be obtained by solving Problem~\ref{prob:convex_finite}.
For the computation, we used the package CVX with MATLAB~\cite{cvx}. 

\begin{figure}[t]
	\centering
	\includegraphics[width=0.49\linewidth]{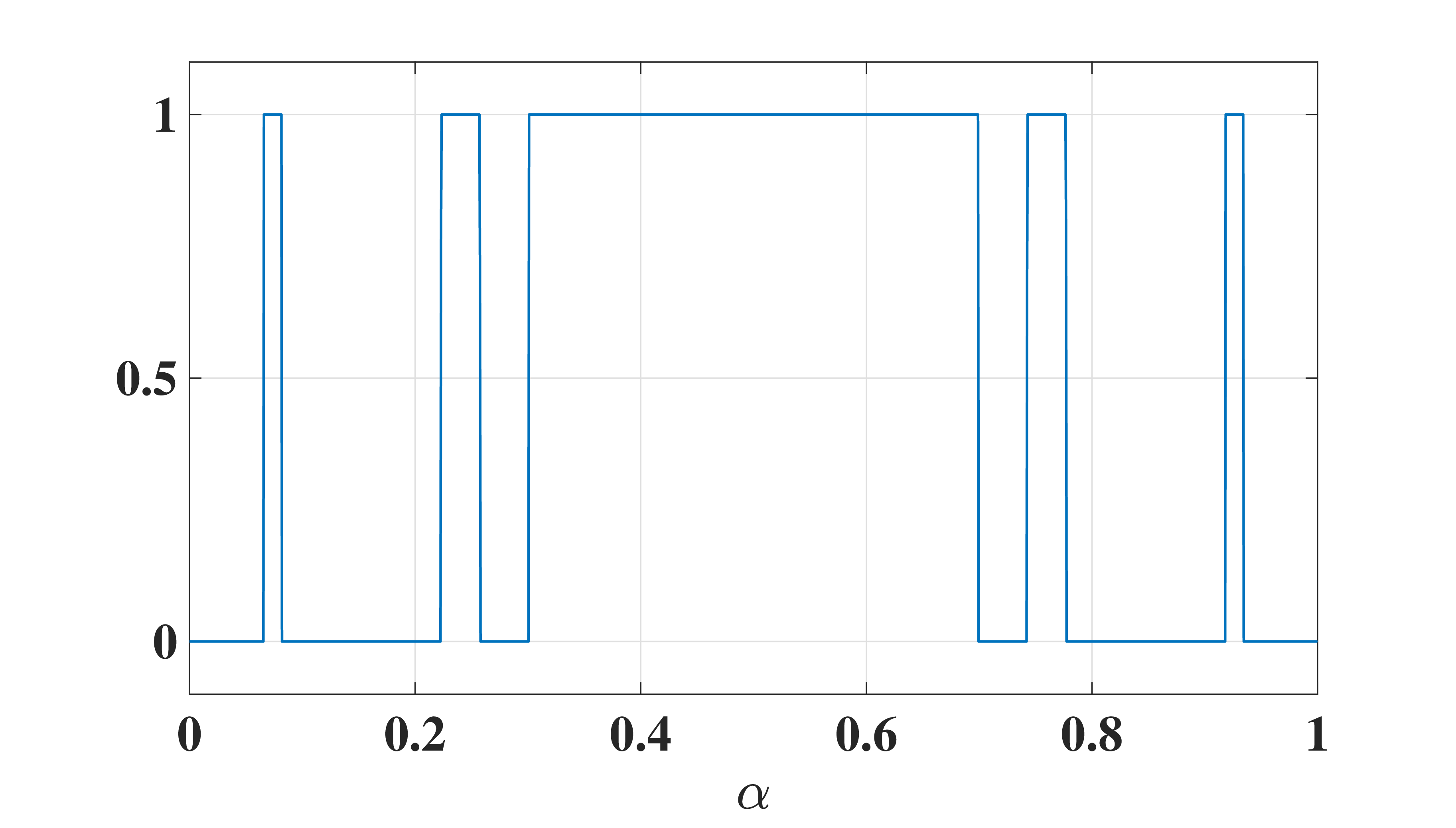}
	\includegraphics[width=0.49\linewidth]{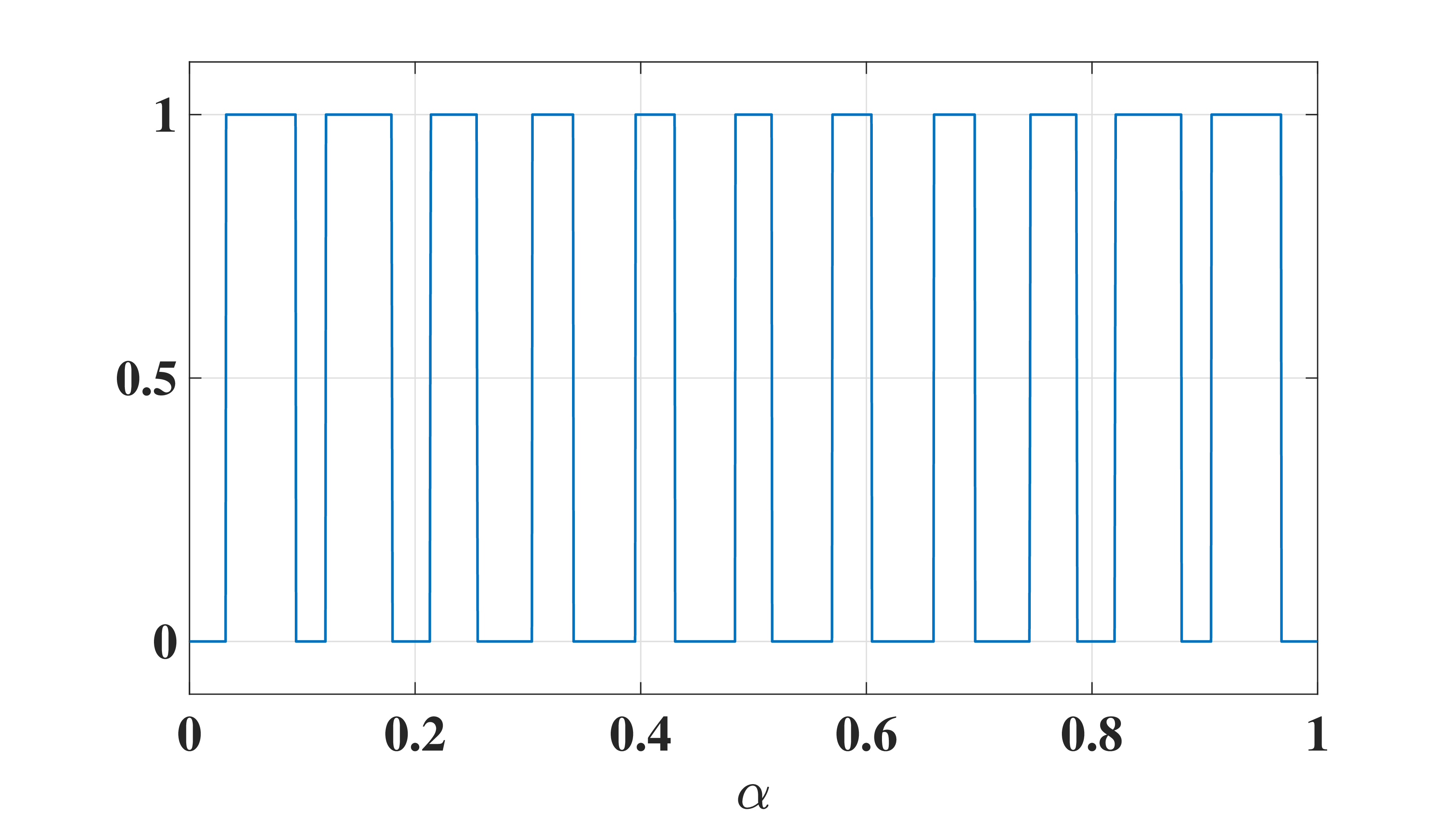}
	\caption{The optimal solutions to Problem~\ref{prob:convex_finite} for $t_f = 5$ (left) and $t_f = 30$ (right) in Example~1.}
	\label{fig:P0_01}
\end{figure}

\begin{figure}[t]
	\centering
	\includegraphics[width=0.49\linewidth]{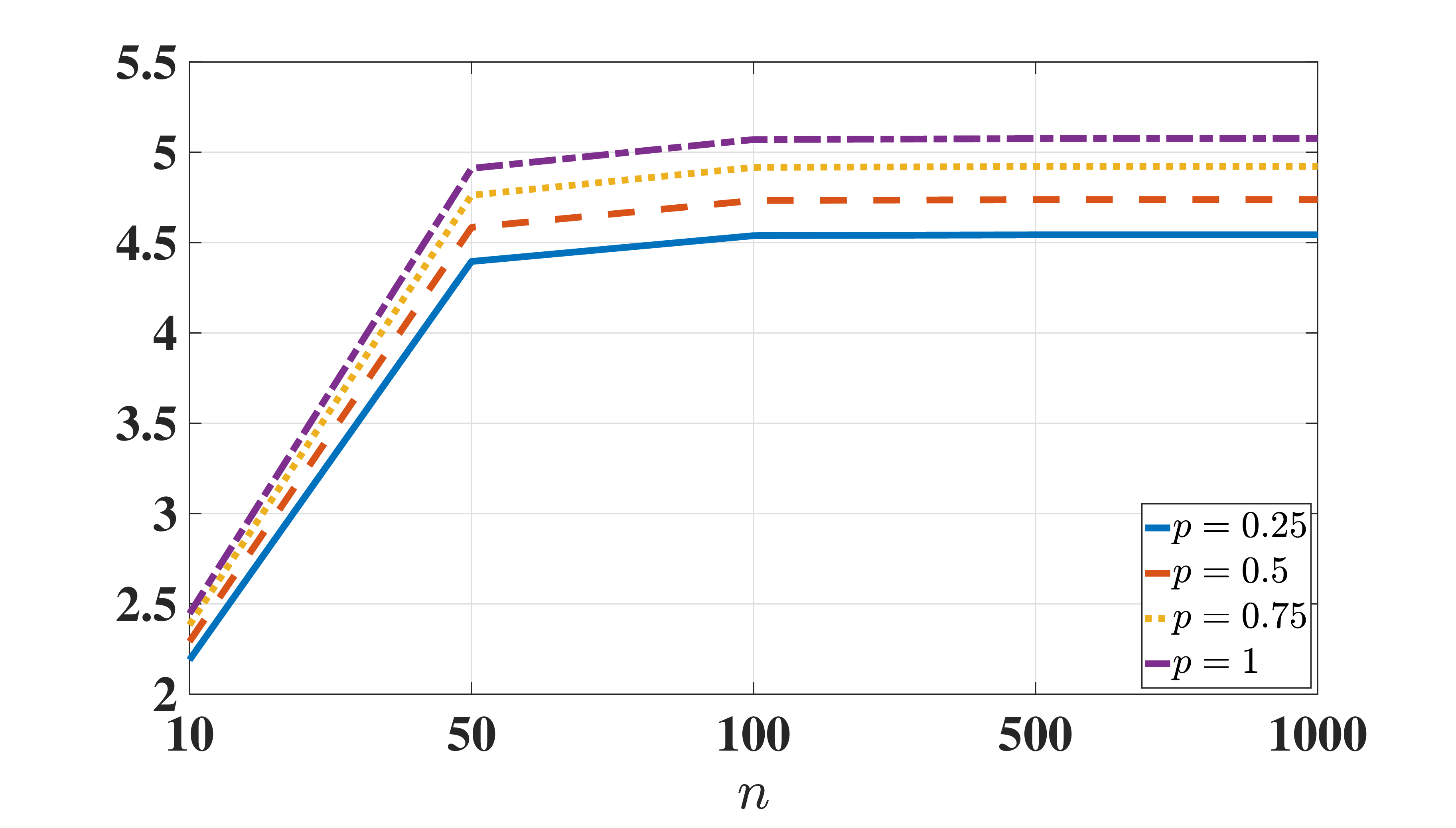}
	\includegraphics[width=0.49\linewidth]{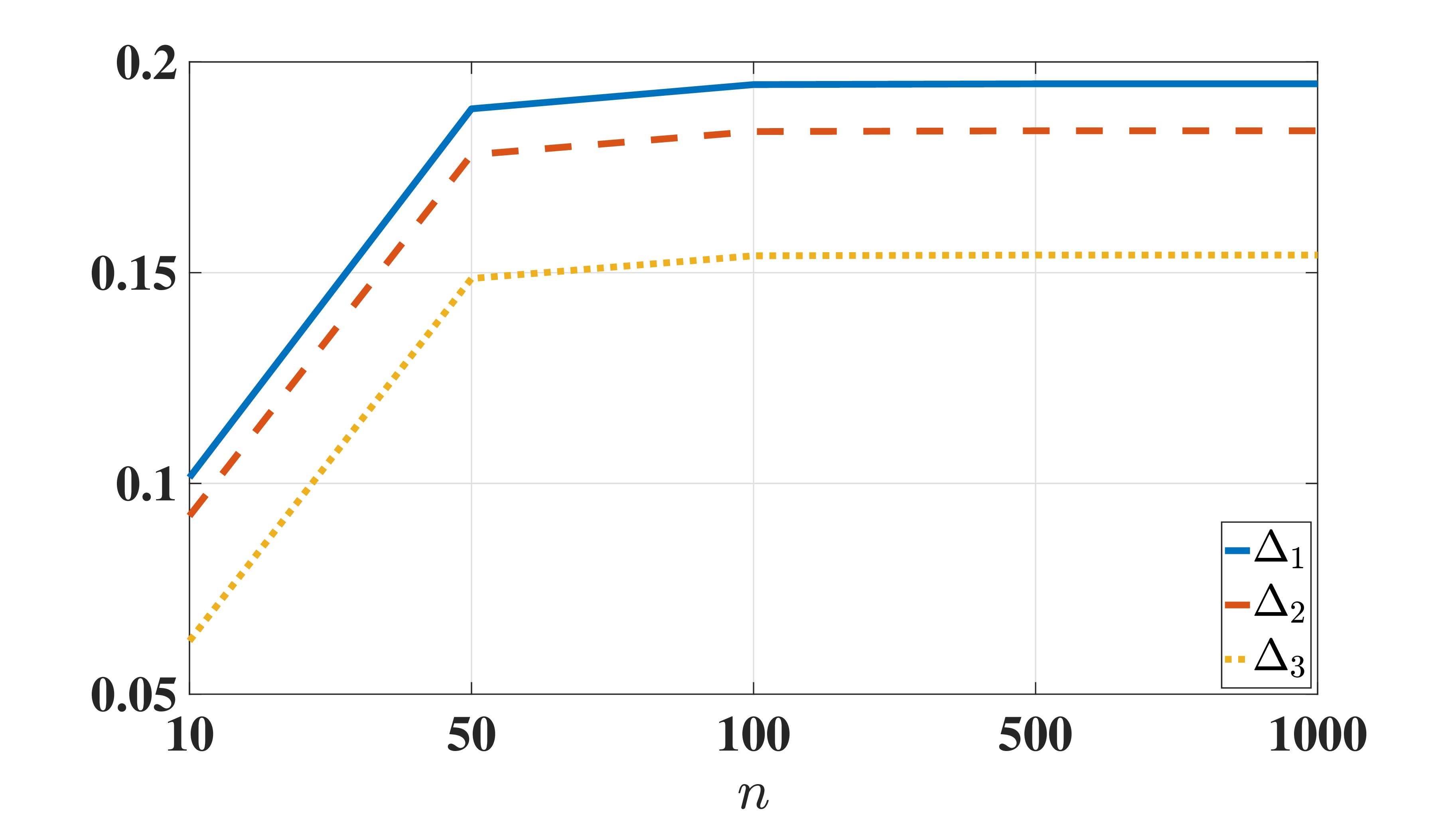}
	\caption{The optimal values $V_n^{(1)}$ for $n \in \{10, 50, 100, 500, 1000\}$, $p \in \{0.25, 0.5, 0.75, 1\}$, and $t_f = 5$ (left) and the improvements $\Delta_i$ (right) in Example~1.}
	\label{fig:Vn_ex1}
\end{figure}

Let $n=100$, $p=0.5$, and $P_0 = 0.1 I$.
Figure~\ref{fig:P0_01} shows the optimal solutions to Problem~\ref{prob:convex_finite} for $t_f \in \{5,  30\}$. 
It can be observed that when the terminal time $t_f$ is large, the optimal intervention is distributed not only in the central region but also near the boundary.
This suggests that the control design accounts for the possible spatial expansion of infection as time evolves. 
We also simulate the behavior of $V_n^{(1)}$ as $n$ increases. 
Figure~\ref{fig:Vn_ex1} shows the results for $n \in \{10, 50, 100, 500, 1000\}$, $p \in \{0.25, 0.5, 0.75, 1\}$, and $t_f = 5$.
It can be observed that $V_n^{(1)}$ converges as $n$ increases, as established in Theorem~\ref{thm:convergence}. 
Furthermore, the improvements $\Delta_i$ in the optimal values as $p$ increases are also shown in Figure~\ref{fig:Vn_ex1}; 
for example, $\Delta_1$ denotes the difference between the optimal values for $p=0.5$ and $p=0.25$.
As $p$ increases, the improvements become smaller for all $n$, 
which suggests that the controllability performance approaches saturation beyond a certain level of intervention. 

\begin{figure}[t]
	\centering
	\includegraphics[width=0.49\linewidth]{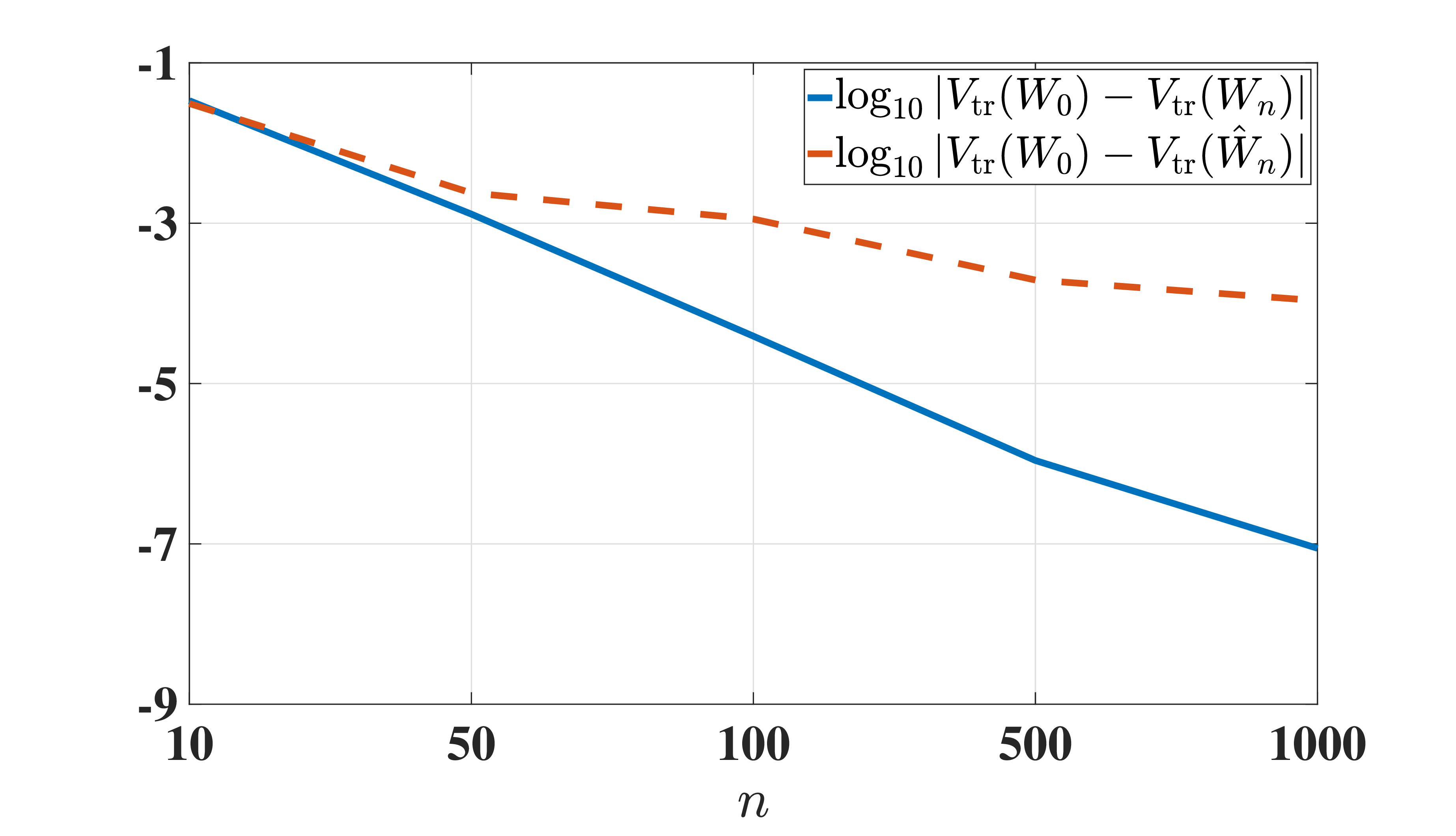}
	\includegraphics[width=0.49\linewidth]{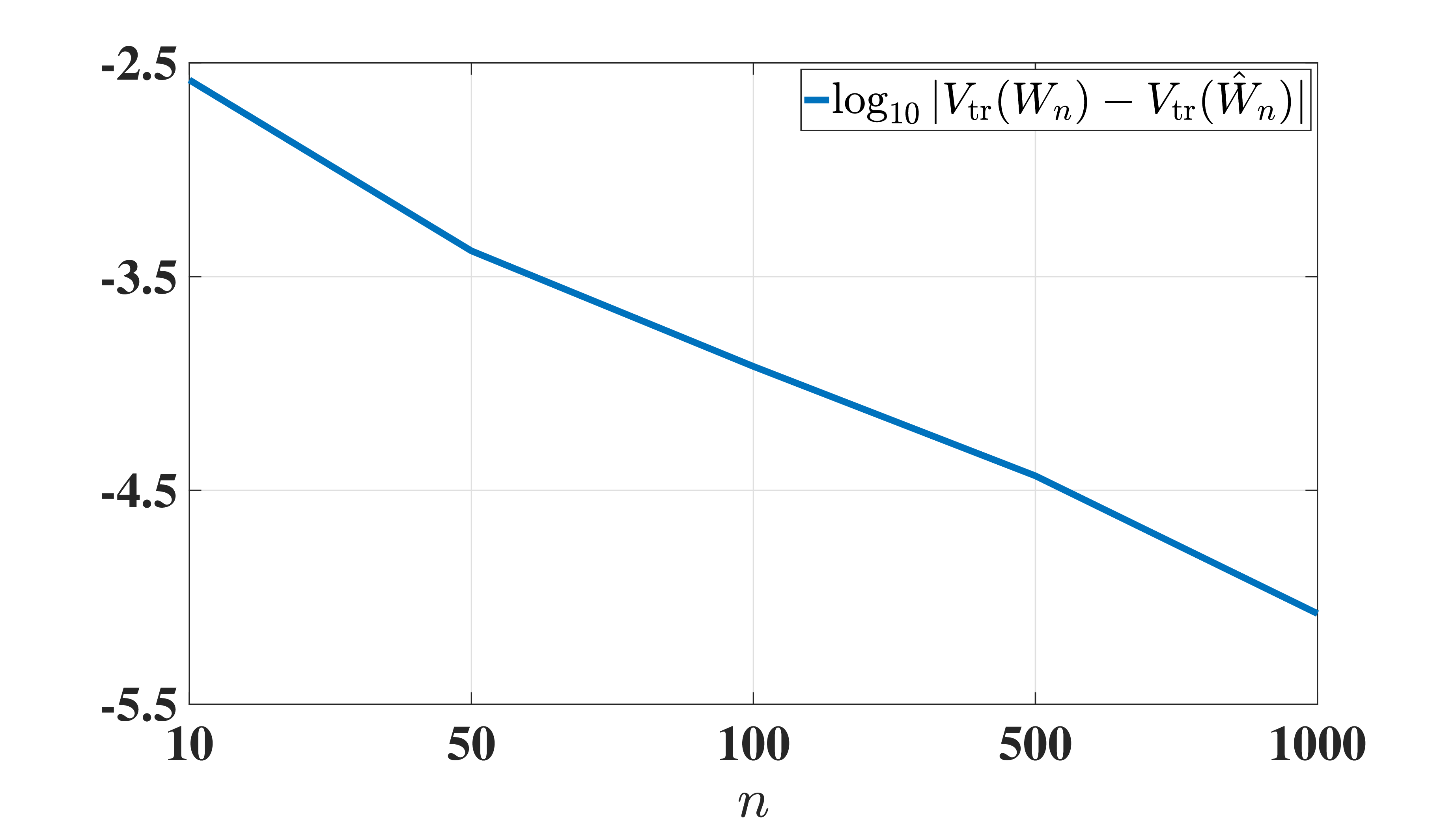}
	\caption{The errors $ \log_{10} E_1^{(n)}$ and $\log_{10} E_2^{(n)}$ (left) and $\log_{10} E_3^{(n)}$ (right) for $n \in \{10, 50, 100, 500, 1000\}$ in Example~2.}
	\label{fig:Vn_ex2}
\end{figure}

\subsection{Example 2}
We next consider the second formulation.
In this example, we simulate the behavior of the value function in Problem~\ref{prob:label_free} for a convergent sequence of graphons and randomly perturbed graphons.
Let us denote by $W_0$ the graphon defined by~\eqref{eq:graphon} and consider the following two graphons.
First, we construct a graphon $W_{n} \in \mathcal{W}_0$ by taking the average of $W_0$ over each step $P_i \times P_j$, where $\{P_i\}$ are defined in Section~\ref{subsec:graphons}. 
The resulting sequence $\{W_n\}$ converges to $W_0$ as $n$ tends to infinity~\cite[Lemma 2.6]{AyuDovSpi24}. 
Next, we generate a graphon $\hat{W}_n \in \mathcal{W}_0$ by adding a random perturbation to $W_n$:
\begin{align*}
	&\hat{W}_n (\alpha, \beta) = W_n(\alpha, \beta) + N_{n, ij}, \quad (\alpha, \beta) \in P_i \times P_j,\\
	&N_{n, ij} = R_{n,ij} \min \left\{ W_{n}(\alpha, \beta), 1 - W_{n}(\alpha, \beta) \right\},
\end{align*}
where $R_{n} \in \mathbb{R}^{n \times n}$ is a symmetric matrix whose diagonal and upper-triangular elements are independently drawn from the uniform distribution on $[-0.1, 0.1]$. 

Let
$A_W = -c_R I + c_I T_W$,
$P_{0, W} = 0.1 I$,
$M_W = m_W^2$,
$m_W = g(A_W)$,
$p = 0.5$,
and
$t_f = 5$,
where
$g(A_W)$ is the function of operator $A_W$ 
with $g(a) = \max\{ a, 0 \}^{0.5}$ for $a \in \mathbb{R}$.
As seen in Remark~\ref{rmk:ex_ass}, Assumptions~\ref{ass:A_label_invariant}, \ref{ass:P0_label_invariant}, and \ref{ass:m_label_invariant} hold.
To evaluate the behavior of the value function, we simulate the following three errors:
$E_n^{(1)} = |V_{\mathrm{tr}}(W_0) - V_{\mathrm{tr}}(W_n)|$,
$E_n^{(2)} = |V_{\mathrm{tr}}(W_0) - V_{\mathrm{tr}}(\hat{W}_n)|$, and
$E_n^{(3)} = |V_{\mathrm{tr}}(W_n) - V_{\mathrm{tr}}(\hat{W}_n)|$.

Figure~\ref{fig:Vn_ex2} shows the results for $n \in \{10, 50, 100, 500, 1000\}$.
Note that for each $n$, we generate 100 independent realizations of $R_n$ and compute $E_n^{(2)}$ and $E_n^{(3)}$ as the averages of $|V_{\mathrm{tr}}(W) - V_{\mathrm{tr}}(\hat{W}_n^{[k]})|$ and $|V_{\mathrm{tr}}(W_n) - V_{\mathrm{tr}}(\hat{W}_n^{[k]})|$ respectively, where $\hat{W}_n^{[k]}$ is the $k$th realization.
All the errors decrease as $n$ increases. 
First, the decrease in $E_n^{(1)}$ indicates that the value function converges along $\{W_n\}$, which is consistent with Theorem~\ref{thm:continuity_V}.
Furthermore, the decreases in $E_n^{(2)}$ and $E_n^{(3)}$ indicate that the effect of random perturbations on the value function becomes smaller as $n$ increases. 
In particular, when we regard $W_n$ as the true network topology of a system with $n$ nodes and $\hat{W}_n$ as an imperfect representation of the network due to uncertainties in its structural information,
the decrease in $E_n^{(3)}$ indicates that the effect of such structural uncertainties becomes smaller as the network size increases. 
This suggests that the proposed method can maintain stable controllability performance even when the exact network topology is not fully available, particularly in large-scale systems.


\section{Conclusion}\label{sec:conclusion}

We studied two actuator placement problems for infinite-dimensional linear systems based on the LQ cost.
In the first formulation, 
we showed that
a relaxed problem gives a sparse solution whose cost value converges to the optimal value of the original problem
under a certain condition.
In the second formulation, we characterized the optimal solutions via a greedy thresholding rule
and reformulated the problem on the graphon space whose value function is H\"{o}lder continuous.


This paper considered actuator placement problems over a fixed time interval. 
In practice, however, the control nodes may need to be updated according to the evolving state distribution and network topology to improve control performance.
Since frequent updates can increase computational and implementation costs, a promising direction for future work is to develop an event-triggered time-varying actuator placement method.
To this end, the authors are currently investigating an approach that updates the control nodes based on the amount of degradation in controllability performance resulting from retaining the current actuator placement.
Furthermore, in large-scale systems, it is generally difficult to obtain complete knowledge of the state distribution and the network topology. 
Therefore, another direction for future work is to extend the proposed method to a learning-based framework using partially observed data, with the aim of developing methods for identifying critical state directions for effective control design or directly selecting control nodes.

\appendices

\section{Proof of Proposition~\ref{prop:geo}} \label{app:geo}

To show Proposition~\ref{prop:geo}, we prepare a lemma.

\begin{lemma}\label{lem:geometry}
Suppose Assumption~\ref{ass:A} holds and $P_0 \in \mathcal{L}_{\mathrm{c}}(L^2_{[0,1]})$.
Then, the following hold:
\begin{enumerate}
	\item Define operators $X: \ell^2 \to L^2_{[0,1]}$ and $Y: \ell^2 \to \ell^2$ by 
	\begin{align*}
		Xq = \sum_{i=1}^{\infty} q_i \phi_i, \quad  
		Y = X' P(t_f)X,
	\end{align*}
	where $q \in \ell^2$.
	Then, $Y$ is bounded and has the bounded inverse $Y^{-1}$ given by 
	\begin{equation}\label{eq:inverse_M}
		Y^{-1} = X' Q(t_f)X.
	\end{equation}
	\item For any $i\in\mathbb{N}$, we have 
	\begin{equation}\label{eq:di_positive}
		d_i \geq e^{-\|A\|_{\mathrm{op}} t_f} \|P_0\|_{\mathrm{op}}^{-1/2} > 0.
	\end{equation}
	\item Define a set
	 $\mathcal{R}_2 = \left\{ q \in \ell^2: (q, Y q) \leq 1 \right\}$.
	Then, for any $i\in\mathbb{N}$, we have
	\begin{equation}\label{eq:app_lem_max}
		\max_{q \in \mathcal{R}_2} q_i = d_i.
	\end{equation}
\end{enumerate}
\end{lemma}

\begin{IEEEproof}
We first show the statement 1).
Note that for any $q \in \ell^2$ we have $\|Xq\|_{2} = \|q\|_{\ell^2}$ from Parseval's identity, 
and hence we have $Xq\in L^2_{[0,1]}$ and $\| X \|_{\mathrm{op}} = 1$.
Note also that the adjoint operator $X': L^2_{[0,1]} \to \ell^2$ is given by $(X' h)_i = (h, \phi_i)$ for any $h \in L^2_{[0, 1]}$ and $i \in \mathbb{N}$, 
and we have $\|X' h\|_{\ell^2}=\|h\|_2$ and $\| X' \|_{\mathrm{op}} = 1$.
Hence, $Y$ is bounded, since $P(t_f)$ is bounded~\cite[Theorem 2.1]{BenDaDelMit07}.
Also, it holds that $X'X=I_{\ell^2}$ and $XX'=I_{L^2_{[0,1]}}$. 
From~\cite[Proposition 5.1, p. 408]{BenDaDelMit07}, we have $Q(t) = P(t)^{-1} \in \mathcal{L}(L^2_{[0,1]})$ for all $t \geq 0$.
Then, the operator $Z = X' Q(t_f)X \in \mathcal{L}(\ell^2)$ satisfies $YZ = ZY=I_{\ell^2}$.

We next show the statement 2). 
Fix any $i \in \mathbb{N}$.
We have
\begin{equation}\label{eq:intro_cost}
\begin{aligned}
\begin{split}
	d_i^2
	&= (\phi_i, e^{-At_f}Q_0e^{-A't_f} \phi_i)
		+ \int_{0}^{t_f} (\phi_i,  e^{-A\tau} B_S B_S' e^{-A'\tau} \phi_i) d\tau \\
	&= e^{-2\lambda_i t_f} (\phi_i, Q_0 \phi_i) + \int_{0}^{t_f} e^{-2\lambda_i \tau} d\tau \| B_S' \phi_i \|_2^2,
\end{split}
\end{aligned}
\end{equation}
where the second equality holds since $A$ is self-adjoint under Assumption~\ref{ass:A}.
Note that
\begin{equation}\label{eq:min_di_3}
\begin{aligned}
\begin{split}
	(\phi_i, Q_0 \phi_i)
	\geq \inf_{\|x\|_2 = 1} (x, Q_0 x)
	= \min_{\delta \in \sigma(Q_0)} \delta
	= \min_{\delta \in \sigma(P_0)} \delta^{-1}
	= \|P_0\|_{\mathrm{op}}^{-1},
\end{split}
\end{aligned}
\end{equation}
where $\sigma(Q_0)$ and $\sigma(P_0)$ denote the spectrums of the operators $Q_0$ and $P_0$ respectively,
the second relation holds by \cite[Lemma A.4.14]{CurZwa20} since $Q_0$ is self-adjoint,
the third relation holds since $0\not\in\sigma(P_0)$ and $\sigma(Q_0) = \left\{\delta^{-1}: \delta \in \sigma(P_0) \right\}$,
and the last relation holds since $P_0$ is non-negative and we have $\max_{\delta \in \sigma(P_0)} \delta = \|P_0\|_{\mathrm{op}}$ by~\cite[Lemma A.4.14]{CurZwa20}.
Since the second term in \eqref{eq:intro_cost} is non-negative, we have 
\begin{equation*}
	d_i^2
	\geq e^{-2\lambda_i t_f} (\phi_i, Q_0 \phi_i)
	\geq e^{-2 \| A \|_{\mathrm{op}} t_f}  \|P_0\|_{\mathrm{op}}^{-1},
\end{equation*}
where the second inequality follows from $|\lambda_i| = \| \lambda_i \phi_i \|_2 = \|A \phi_i \|_2 \leq \|A\|_{\mathrm{op}}$.
This implies the result~\eqref{eq:di_positive}.

We finally show the statement 3). 
Since $P(t_f)$ is non-negative~\cite[Theorem 2.1]{BenDaDelMit07} and has the bounded inverse $Q(t_f)$, 
for all $x \in L^2_{[0,1]}$ we have 
\begin{align*}
	(P(t_f)x, x) 
	\geq \|x\|_2^2 \inf_{\|y\|_2 = 1}(P(t_f)y, y) 
	= \| x \|_2^2 \|Q(t_f)\|_{\mathrm{op}}^{-1},
\end{align*}
where the second relation can be verified using the same argument as in~\eqref{eq:min_di_3}.
This gives 
\begin{equation}
\begin{split}
\begin{aligned}\label{eq:inverse_positive_1}
	(Yq, q) 
	= (P(t_f) X q, X q)
	\geq \| X q \|_2^2 \|Q(t_f)\|_{\mathrm{op}}^{-1}
	= \| q \|_{\ell^2}^2 \|Q(t_f)\|_{\mathrm{op}}^{-1}
\end{aligned}
\end{split}
\end{equation}
for all $q \in \ell^2$.
Also, we have
\begin{equation}\label{eq:inverse_positive_2}
	(Zq, q) 
	= (Zq, Y Zq)
	\geq \| Zq \|_{\ell^2}^2 \|Q(t_f)\|_{\mathrm{op}}^{-1}
\end{equation}
for all $q \in \ell^2$, where $Z = Y^{-1}$.
Hence, it follows from~\eqref{eq:inverse_positive_2} and \cite[Lemma A.3.82]{CurZwa20} that 
there exists a positive operator $\hat{Z} \in \mathcal{L}(\ell^2)$ such that $\hat{Z}^2 = Y^{-1}$.
Also, from~\eqref{eq:inverse_positive_1} and \cite[Lemma A.3.84]{CurZwa20}, 
there exists a positive operator $\hat{Y} \in \mathcal{L}(\ell^2)$ such that $\hat{Y}^2 = Y$ and $\hat{Y}^{-1} = \hat{Z}$.
Here, we fix any $i \in \mathbb{N}$.
Then, for any $q \in \mathcal{R}_2$ we have
\begin{align*}
	q_i 
	&= (q, e_i) 
		= (q, \hat{Y} \hat{Z} e_i)	
		= (\hat{Y} q, \hat{Z} e_i) \\
	&\leq \| \hat{Y} q \|_{\ell^2} \| \hat{Z} e_i \|_{\ell^2}
		= \sqrt{( q, Yq)} \sqrt{( e_i, Y^{-1} e_i)} \\
	&\leq  \sqrt{( e_i, Y^{-1} e_i)},
\end{align*}
where $e_i$ is the $i$th canonical vector in $\ell^2$.
From~\eqref{eq:inverse_M}, we have 
\begin{equation}\label{eq:ei_Minverse}
	(e_i, Y^{-1} e_i) 
	= (X e_i, Q(t_f)X e_i) 
	= (\phi_i, Q(t_f)\phi_i) 
	= d_i^2,
\end{equation}
which gives $q_i \leq  d_i$.
Define
$q^{(i)} = \frac{1}{d_i} Y^{-1} e_i$.
From~\eqref{eq:ei_Minverse}, we have $q^{(i)} \in \mathcal{R}_2$, since
$(q^{(i)}, Y q^{(i)}) = \frac{1}{d_i^2} (Y^{-1} e_i, e_i) = 1$.
We also have 
$q_i^{(i)} = (q^{(i)} , e_i) = \frac{1}{d_i} (Y^{-1} e_i, e_i) = d_i$
from~\eqref{eq:ei_Minverse}.
Thus, the maximum in \eqref{eq:app_lem_max} is attained. 
\end{IEEEproof}

Now, we show Proposition~\ref{prop:geo}.
Fix any $i\in\mathbb{N}$.
We first show that $\mathcal{H}_{i}^{+}$ is a supporting hyperplane to the set $\mathcal{R}_1$ at a boundary point.
Put $x^{(i)} = \frac{1}{d_i}Q(t_f)\phi_i$, where $d_i>0$ by~\eqref{eq:di_positive} in Lemma~\ref{lem:geometry}.
It is clear that $(x^{(i)}, \phi_i) = d_i$.
This implies $x^{(i)} \in \mathcal{H}^{+}_{i}$.
Also, we have
\begin{equation}\label{eq:x_Px}
\begin{aligned}
\begin{split}
	\left(x^{(i)}, P(t_f) x^{(i)}\right)
	= \frac{1}{d_i} \left(x^{(i)}, \phi_i\right)
	=1,
\end{split}
\end{aligned}
\end{equation}
which implies $x^{(i)} \in \mathcal{R}_{1}$.
Also, \eqref{eq:x_Px} implies that $x^{(i)}$ is a boundary point of $\mathcal{R}_{1}$.
Indeed, for any $\varepsilon>0$, we have
$\left(1 + \frac{\varepsilon}{2\|x^{(i)}\|_2}\right) x^{(i)} \in \left( L^2_{[0,1]} \backslash \mathcal{R}_1 \right) \cap U(x^{(i)}; \varepsilon) $ 
and
$\left(1 - \frac{\varepsilon}{2\|x^{(i)}\|_2}\right) x^{(i)} \in \mathcal{R}_1 \cap U(x^{(i)}; \varepsilon)$,
where $U(x^{(i)}; \varepsilon)$ is an open ball defined by 
$U(x^{(i)}; \varepsilon) = \{y\in L^2_{[0,1]}: \|y-x^{(i)}\|_2 < \varepsilon\}$.
Note that
\begin{align*}
	\mathcal{R}_1 
	& = \{Xq: (Xq, P(t_f)Xq) \leq 1, q \in \ell^2\} \\
	& = \{Xq: (q, Yq) \leq 1, q \in \ell^2\}.
\end{align*}
Then, for any $x\in\mathcal{R}_1$, there exists $q\in\mathcal{R}_2$ such that $x=Xq$,
and we have
\begin{align*}
	(x, \phi_i)
	= (q, X' \phi_i) 
	= (q, e_i) 
	= q_i
	\leq d_i = (x^{(i)}, \phi_i),
\end{align*}
where the fourth relation follows from \eqref{eq:app_lem_max}. 
Hence, $\mathcal{H}_{i}^{+}$ is a supporting hyperplane to $\mathcal{R}_1$ at a boundary point $x^{(i)}$.
Here, the function $\chi(x) = (x, P(t_f)x) - 1$ is continuous, convex, and Gateaux differentiable at each $x \in L^2_{[0,1]}$, 
where the Gateaux differential of $\chi$ at $x$ is given by $2 P(t_f) x$.
Hence, from~\cite{HeXu13}, $\mathcal{H}_{i}^{+}$ is the unique supporting hyperplane to $\mathcal{R}_1$ at $x^{(i)}$.

Finally, we can similarly show that $\mathcal{H}_{i}^{-}$ is the unique supporting hyperplane to the set $\mathcal{R}_1$ at a boundary point $-x^{(i)}$.

\section{Proof of Lemma~\ref{lem:label_free}} \label{sec:app_label_free}

We first show the statement~1). 
We have
\begin{align*}
	\left[ U_{\psi^{-1}} U_{\psi} f \right](\alpha)
	&= \left[ U_{\psi} f\right](\psi^{-1}(\alpha))
	= f(\psi(\psi^{-1}(\alpha)))
	= f(\alpha)\\
	&= f(\psi^{-1}(\psi(\alpha)))
	= \left[ U_{\psi^{-1}} f\right](\psi(\alpha))
	= \left[ U_{\psi} U_{\psi^{-1}} f \right](\alpha)
\end{align*}
for any $f \in L^2_{[0, 1]}$ and $\alpha \in [0, 1]$.
This implies $U_{\psi^{-1}} U_{\psi} = U_{\psi} U_{\psi^{-1}} = I$, and hence $U_{\psi^{-1}} = {U_{\psi}}^{-1}$.
Note also that
\begin{align*}
	\left( U_{\psi} f, g \right)
	&= \int_{0}^{1} f(\psi(\alpha)) g(\alpha) d\alpha
	= \int_{0}^{1} f(\alpha) g(\psi^{-1}(\alpha)) d\alpha\\
	&= \int_{0}^{1} f(\alpha) \left[ U_{\psi^{-1}}g\right](\alpha) d\alpha
	=\left( f, U_{\psi^{-1}} g \right)
\end{align*}
for any $f, g\in L^2_{[0, 1]}$,
where the second equality follows from~\cite[Appendix A.3.2]{lov12}.
This gives $U_{\psi^{-1}} = {U_{\psi}}'$.
Thus, $U_{\psi}$ is unitary, and we have
\begin{align*}
	\left\| U_{\psi} D U_{\psi^{-1}} \right\|_{\mathrm{op}}
	= \left\| D U_{\psi^{-1}} \right\|_{\mathrm{op}}
	= \left\| {U_{\psi^{-1}}}' D' \right\|_{\mathrm{op}}
	= \left\| U_{\psi} D' \right\|_{\mathrm{op}}
	= \left\| D' \right\|_{\mathrm{op}}
	= \left\| D \right\|_{\mathrm{op}}
\end{align*}
for any $D \in \mathcal{L}(L^2_{[0,1]})$, 
where the first and fourth equalities follow from~\cite[Theorem 12.13]{Rud05},
and the second and fifth equalities follow from~\cite[Lemma A.3.63]{CurZwa20}.

The statement~2) can be verified as follows:
For any $S \in \mathcal{S}_0$ and $\psi \in \Psi$, we have 
\begin{align*}
	\left[ B_{S^\psi} f \right](\alpha) 
	&= S(\psi(\alpha)) f(\alpha) 
	= S(\psi(\alpha)) \left[ U_{\psi^{-1}} f \right](\psi(\alpha))\\
	&= \left[ B_S U_{\psi^{-1}} f \right](\psi(\alpha))
	= \left[ U_\psi B_S U_{\psi^{-1}} f \right](\alpha)
\end{align*}
for any $f \in L^2_{[0, 1]}$ and $\alpha \in [0, 1]$.

The statement~3) can be verified as follows:
For any $W \in \mathcal{W}_0$, any $S \in \mathcal{S}_0$, and any $\psi \in \Psi$, we have 
\begin{align*}
	G(W^\psi, S^\psi)
	&= \int_{0}^{T} e^{-A_{W^\psi} \tau} B_{S^\psi} {B_{S^\psi}}' e^{-{A_{W^\psi}}' \tau} d\tau\\
	&= \int_{0}^{T} e^{- U_\psi A_{W} {U_\psi}^{-1} \tau} B_{S^\psi} {B_{S^\psi}}' e^{-U_\psi {A_W}' {U_\psi}^{-1}\tau} d\tau\\
	&= U_\psi \int_{0}^{T} e^{- A_{W} \tau} B_{S} {B_{S}}' e^{-{A_W}' \tau} d\tau {U_\psi}^{-1},
\end{align*}
where Assumption~\ref{ass:A_label_invariant} is used in the second equality, 
and the third equality follows from the statement~2).

We next show the statement~4).
Fix any $W \in \mathcal{W}_0$.
From Assumption~\ref{ass:P0_label_invariant}, there exists $\kappa>0$ such that $(P_{0,W} f, f) \geq \kappa \| f \|_2^2$ for any $f \in L^2_{[0, 1]}$.
Then, we have
\begin{align*}
	(P_{0, W^\psi} f, f) 
	= (P_{0, W} {U_{\psi}}^{-1} f, {U_{\psi}}^{-1} f)
	\geq \kappa \| {U_{\psi}}^{-1} f \|_2^2
	= \kappa \| f \|_2^2
\end{align*}
for any $\psi \in \Psi$ and  $f \in L^2_{[0, 1]}$, 
where the first equality follows from Assumption~\ref{ass:P0_label_invariant} and the statement~1).
Hence, $P_{0, W^\psi}$ is coercive, and $Q_{0, W^\psi} = {P_{0, W^\psi}}^{-1} \in \mathcal{L}(L^2_{[0, 1]})$.
Thus, we have
$Q_{0, W^\psi}
= \left( U_{\psi} P_{0, W} {U_{\psi}}^{-1} \right)^{-1}
= U_{\psi} {P_{0, W}}^{-1} {U_{\psi}}^{-1}$.

We next show the statement~5).
Note that for any $W \in \mathcal{W}_0$ and any $\psi \in \Psi$, we have
\begin{equation}\label{eq:equivalence_relabeling}
\begin{aligned}
\begin{split}
	J_{\mathrm{tr}}(W^\psi, S^\psi)
	= {\mathrm{tr}} \left[ U_{\psi} M_W Q_{0, W} {U_{\psi}}^{-1} \right] + {\mathrm{tr}} \left[ U_{\psi} M_W G(W, S) {U_{\psi}}^{-1} \right]
	= J_{\mathrm{tr}}(W, S)
\end{split}
\end{aligned}
\end{equation}
for any $S \in \mathcal{S}_0$, 
where the first equality follows from Assumption~\ref{ass:m_label_invariant} and the statements~3) and~4),
and the second equality follows from a property of trace~\cite[p.~524]{Kato66}.
Hence,
\begin{equation}\label{eq:cost_label_invariant_1}
	\sup_{S \in \mathcal{S}_0} J_{\mathrm{tr}}(W, S)
	= \sup_{S \in \mathcal{S}_0} J_{\mathrm{tr}}(W^\psi, S^\psi).
\end{equation}
Note also that for any $S \in \mathcal{S}_0$ and $\psi \in \Psi$, we have $U_{\psi} S \in \mathcal{S}_0$ and $U_{\psi^{-1}} S \in \mathcal{S}_0$.
Indeed, we have $\left[ U_{\psi} S \right](\alpha) = S(\psi(\alpha)) \in \{0, 1\}$ for almost all $\alpha \in [0, 1]$ and
\begin{align*}
	\| U_{\psi} S \|_0 
	= \int_{0}^{1} S (\psi(\alpha)) d\alpha 
	= \int_{0}^{1} S (\alpha) d\alpha
	= \| S \|_0
	\leq p.
\end{align*}
Similarly, we have $\left[ U_{\psi^{-1}} S\right](\alpha) \in \{0, 1\}$ for almost all $\alpha \in [0, 1]$ and
$\| U_{\psi^{-1}} S \|_0 = \| S \|_0 \leq p$, since $\psi^{-1}$ is also measure preserving.
Then, we have
\begin{equation}\label{eq:cost_label_invariant_2}
	\sup_{S \in \mathcal{S}_0} J_{\mathrm{tr}}(W^\psi, S^\psi) 
	\leq \sup_{S \in \mathcal{S}_0} J_{\mathrm{tr}}(W^\psi, S),
\end{equation}
since for any $\varepsilon>0$, there exists $S_\varepsilon \in \mathcal{S}_0$ such that 
\[
	\sup_{S \in \mathcal{S}_0} J_{\mathrm{tr}}(W^\psi, S^\psi) - \varepsilon
	< J_{\mathrm{tr}}(W^\psi, S_\varepsilon^\psi)
	\leq \sup_{S \in \mathcal{S}_0} J_{\mathrm{tr}}(W^\psi, S).
\]
Similarly, we can show
\begin{equation}\label{eq:cost_label_invariant_3}
	\sup_{S \in \mathcal{S}_0} J_{\mathrm{tr}}(W^\psi, S) 
	\leq \sup_{S \in \mathcal{S}_0} J_{\mathrm{tr}}(W^\psi, S^\psi).
\end{equation}
The result follows from~\eqref{eq:cost_label_invariant_1}, \eqref{eq:cost_label_invariant_2}, and \eqref{eq:cost_label_invariant_3}.

The statement~6) holds, since we have
\[
	\| A_W \|_{\mathrm{op}} - \| A_{W_0} \|_{\mathrm{op}} \leq \| A_W - A_{W_0} \|_{\mathrm{op}} \leq c \| W \|_{\square}^r \leq c
\]
for any $W \in \mathcal{W}_0$, where $W_0 = 0$.

We next show the statement~7).
Define a function $\epsilon$ on $\mathcal{W}_0$ by
$\epsilon(W) = \min\{\delta: \delta \in \sigma(P_{0,W}) \}$. 
Since we have
\begin{align*}
	(P_{0,W} f, f) 
	\geq \| f \|_2^2 \inf_{\| y \|_2 = 1} (P_{0,W} y, y) 
	= \| f \|_2^2 \epsilon(W)
	\geq \| f \|_2^2 \inf_{W\in\mathcal{W}_0} \epsilon(W)
\end{align*}
for any $f \in L^2_{[0,1]}$ and $W \in \mathcal{W}_0$,
it suffices to show $\inf_{W \in \mathcal{W}_0} \epsilon(W) > 0$.
Note that we have
\begin{equation}\label{eq:unifrom_coercive_1}
\begin{aligned}
\begin{split}
	 \epsilon(W)
	= \inf_{\| y \|_2=1} (P_{0,W} y, y) 
	= \inf_{\| y \|_2=1} \left(P_{0,W} {U_\psi}^{-1} y, {U_\psi}^{-1} y\right) 
	=\epsilon(W^\psi) 
\end{split}
\end{aligned}
\end{equation}
for any $\psi \in \Psi$ and $W \in \mathcal{W}_0$.
Note also that for any $W_1, W_2 \in \mathcal{W}_0$ and $f \in L^2_{[0,1]}$ with $\| f \|_2 = 1$ we have
\begin{align*}
	(P_{0,W_1} f, f) 
	= (P_{0,W_2} f, f) + \left( \left(P_{0,W_1} - P_{0,W_2} \right) f, f\right) 
	\geq \epsilon(W_2) - \left\| P_{0,W_1} - P_{0,W_2} \right\|_{\mathrm{op}}.
\end{align*}
Since this holds for all such $f$, we obtain
$ \epsilon(W_2) - \epsilon(W_1) \leq \left\| P_{0,W_1} - P_{0,W_2} \right\|_{\mathrm{op}}$.
By interchanging the roles of $W_1$ and $W_2$, we obtain $ |\epsilon(W_1) - \epsilon(W_2)| \leq \left\| P_{0,W_1} - P_{0,W_2} \right\|_{\mathrm{op}}$.
Hence,
\begin{equation}\label{eq:unifrom_coercive_2}
	| \epsilon(W_1) - \epsilon(W_2) | 
	\leq 	c \| W_1 - W_2 \|_{\square}^r
\end{equation}
by Assumption~\ref{ass:P0_label_invariant}.
This gives 
\[
	| \epsilon(W_1) - \epsilon(W_2) | 
	= | \epsilon(W_1) - \epsilon(W_2^\psi) | 
	\leq c \| W_1 - W_2^\psi \|_{\square}^r
\]
for any $\psi \in \Psi$,
where 
the first relation follows from~\eqref{eq:unifrom_coercive_1}
and the second relation follows from~\eqref{eq:unifrom_coercive_2} and $W_2^\psi \in \mathcal{W}_0$.
By taking the infimum over $\psi \in \Psi$, we obtain
\[
	| \epsilon(W_1) - \epsilon(W_2) | \leq c \delta_\square(W_1, W_2)^r.
\]
Thus, $\epsilon$ is continuous with respect to the cut distance $\delta_\square$.
Since the space $(\tilde{W}_0, \delta_\square)$ is compact~\cite[Theorem 9.23]{lov12}, there exists $W^\star \in \mathcal{W}_0$ such that $\epsilon(W^\star) = \inf_{W\in\mathcal{W}_0} \epsilon(W)$.
By Assumption~\ref{ass:P0_label_invariant},
we have $P_{0,W^\star} \in \mathcal{L}_{\mathrm{c}}(L^2_{[0,1]})$, 
which implies $\epsilon(W^\star) > 0$.
Note also that
$\| Q_{0, W} \|_{\mathrm{op}} = \epsilon(W)^{-1} \leq \epsilon(W^\star)^{-1} < \infty$
for any $W \in \mathcal{W}_0$.

Finally, the statement~8) can be verified in a manner similar to the proof of the statement~6).

\bibliographystyle{IEEEtran}
\bibliography{IEEEabrv,autosam}

\end{document}